\documentclass[11pt]{article}
\usepackage[margin=2.5cm]{geometry}
\usepackage{amsmath,amssymb,amsthm}
\usepackage[shortlabels]{enumitem}
\usepackage{booktabs}
\usepackage{graphicx}
\usepackage{xcolor}
\usepackage[colorlinks=true,linkcolor=blue!50!black,citecolor=green!40!black]{hyperref}
\usepackage{dsfont}
\newcommand{\ind}{\mathds 1}
\usepackage{subcaption}
\newcommand{\BB}[1]{\mathbb{#1}}
\newcommand{\CAL}[1]{\mathcal{#1}}

\DeclareMathOperator{\argmin}{argmin}

\newtheorem{theorem}{Theorem}[section]
\newtheorem{proposition}[theorem]{Proposition}
\newtheorem{lemma}[theorem]{Lemma}
\newtheorem{corollary}[theorem]{Corollary}
\theoremstyle{definition}
\newtheorem{definition}[theorem]{Definition}

\theoremstyle{remark}
\newtheorem{remark}[theorem]{Remark}

\begin{document}
\title{Microscopic weak selection principle for a rank-based particle system across the pulled–pushed transition}

\author{%
	F.~E. Bravo Lozano\thanks{Facultad de Ciencias,  
		UNAM, M\'exico. Email: {frank.bravo@ciencias.unam.mx}}
	\and 
	N. Soprano-Loto\thanks{Inria, Paris Centre. Email: {nahuel.soprano-loto@inria.fr} }}

\maketitle		
\begin{abstract}
	We study the $(3,\theta)$-branching Brownian motion, a rank-based particle system in which $N$
	particles move as independent Brownian motions on the line and, at rate $\lambda N$, three of them
	are chosen uniformly at random and the lowest one jumps onto the highest with probability
	$\theta$, or onto the middle one with probability $1-\theta$. Groisman and Soprano-Loto proved
	that its hydrodynamic limit is a reaction--diffusion equation, that the rightmost particle has an
	asymptotic speed $w_N$ satisfying $\liminf_N w_N\ge c^*$, where $c^*$ is the minimal speed of the traveling fronts of this equation. It is a classical fact that this equation has a transition at
	$\theta=\frac13$ between pulled and pushed 
	fronts. In this paper we complete the result of Groisman and Soprano-Loto for the $(3,\theta)$-BBM by
proving the matching upper bound $\limsup_{N\to\infty}w_N\le c^*$. This establishes the microscopic selection principle for every
$\theta\in(0,1)$, on both sides of the pulled--pushed transition. 
\end{abstract}



\section{Introduction}\label{sec:intro}

The interplay between the microscopic and macroscopic dynamics of particle systems has been studied
extensively in the past decades. A central question is how properties of the microscopic system,
such as the speed of its front, relate to the reaction--diffusion equation that describes it in the
large population limit. One of the first results of this kind is due to Bramson et al.\
\cite{Bramson1986}, who proved a \emph{microscopic (weak) selection principle} (MSP) in the following sense. They
studied a particle system on $\mathbb Z$ depending on a parameter $\gamma$ whose hydrodynamic limit as $\gamma\to\infty$ is the Fisher--KPP equation. They showed that, for each $\gamma$, the system seen from its
rightmost particle has a unique invariant measure, and that the velocity of the rightmost particle,
suitably rescaled, converges as $\gamma\to\infty$ to the minimal speed of the travelling waves of
the limiting equation. 

The Fisher--KPP equation belongs to a wide family of reaction-diffusion equations with different kinds of behavior that depend on the reaction term. More precisely, consider the partial differential equation $\partial_t u = \tfrac12\partial_{xx} u + G(u)$ where $G\in C^1([0,1])$ satisfies $G(0)=G(1)=0, G(u)>0$ for $u\in(0,1), G'(0)>0, G'(1)<0 .$ An important feature of this type of reaction--diffusion equation is that they admit traveling front solutions of the form $
u(t,x)=w_c(x-ct),$
where $c$ is the wave speed and $w_c$ is the traveling wave profile associated to $c$. Traveling fronts
exist if and only if $c\ge c^*$, for a finite minimal speed $c^*\ge \sqrt{2G'(0)}$. In particular, when $c^* = \sqrt{2G'(0)}$ the front $w_{c^*}$ is called \emph{pulled} and whenever $c^*> \sqrt{2G'(0)}$ it is called \emph{pushed}. These equations satisfy a (macroscopic) selection principle in the sense that the particular front that is seen depends on the tail of the initial condition (for more details see Section \ref{sec:pde}). 

\subsection{The model and the main result}\label{sec:intro-main}

We study a particular instance of the $(N,p)$-BBM of \cite{GSL21}, which we call the
$(3,\theta)$-BBM. There are $N$ particles, labelled by $u\in\mathcal N:=\{1,\dots,N\}$, moving as
independent Brownian motions on the line; at rate $\lambda N$, a triple of particles is chosen
uniformly at random, and its lowest particle jumps onto the highest one with probability
$\theta\in(0,1)$, and onto the middle one with probability $1-\theta$. We write $X^N_t(u)$ for the
position of particle $u$ at time $t$, take $\lambda=\frac13$, and set
$\rho:=\frac{1-\theta}\theta\in(0,\infty)$. Groisman and Soprano-Loto \cite{GSL21} proved that, if
the initial empirical tail functions converge, then the fraction of particles to the right of $x$
at time $t$ converges, uniformly in $x$ and in probability as $N\to\infty$, to the solution of
\begin{equation}\label{eq:intro-hydro}
	\partial_tu=\tfrac12\,\partial_{xx}u+\tfrac1{1+\rho}\,u(1-u)(1+\rho u)
\end{equation}
(see Section~\ref{sec:model}). This equation has traveling fronts $u(t,x)=w(x-ct)$ if and only if
$c\ge c^*_\rho$, where
\begin{equation}\label{eq:intro-cstar}
	c^*_\rho=
	\begin{cases}
		\sqrt{\dfrac{2}{1+\rho}}, & \rho\le2,\\[10pt]
		\dfrac{\rho+2}{2\sqrt{\rho(1+\rho)}}, & \rho>2,
	\end{cases}
\end{equation}
and the minimal front is pulled for $\rho\le2$ ($\theta\ge\frac13$) and pushed for $\rho>2$
($\theta<\frac13$) (see Section~\ref{sec:pde}). They also proved \cite[Proposition~6.1]{GSL21} that,
for every $N\ge3$, there is a deterministic $w_N\in\BB R$ such that, for every initial
configuration $\mathbf X^N_0\in\BB R^N$,
\begin{equation}\label{eq:speed}
	\lim_{t\to\infty}\frac1t\max_{u\in\mathcal N}X^N_t(u)=w_N\qquad\text{almost surely and in }L^1,
\end{equation}
and that \cite[Proposition~6.2]{GSL21}
\begin{equation}\label{eq:lower}
	\liminf_{N\to\infty}w_N\ge c^*_\rho .
\end{equation}
Our main result is the microscopic selection principle for every $\theta\in(0,1)$.

\begin{theorem}\label{thm:main}
	For every $\rho\in(0,\infty)$, $\displaystyle\lim_{N\to\infty}w_N=c^*_\rho$.
\end{theorem}

Using \eqref{eq:lower}, Theorem~\ref{thm:main} follows from the matching upper bound, which is our
contribution.

\begin{proposition}\label{lem:upper}
	For every $\rho\in(0,\infty)$, $\displaystyle\limsup_{N\to\infty}w_N\le c^*_\rho$.
\end{proposition}

To our knowledge, this is the first microscopic selection principle for a particle system whose
hydrodynamic limit has pushed fronts. We focused on the $(3,\theta)$-BBM for clarity (see Remark~\ref{rem:general} for a comment on
generalizations to $(N,p)$-BBMs whose reaction term satisfies \eqref{eq:Fcond}).

\begin{remark}
    In the proof of \eqref{eq:lower}, Groisman \& Soprano-Loto use that, for every $p$, the
$(N,p)$-BBM seen from its leftmost particle has a unique stationary distribution $\nu^N$
\cite[Proposition~6.4]{GSL21}, and that $w_N$ is the time derivative of the expected empirical mean
of the process started from this distribution \cite[Proposition~6.5]{GSL21}. A monotonicity
argument compares the stationary start with a deterministic configuration, and they conclude using
known facts of the hydrodynamic limit (Theorem~\ref{thm:hdl}). A similar comparison is not available
for an upper bound, because the stationary configuration of the process seen from its leftmost
particle is not below any deterministic configuration.
\end{remark}

The main difficulty in establishing this upper bound is that, when
considering the \emph{fertility} of a particle, understood as the rate at which it receives jumps from
other particles, the most fertile particle is no longer the rightmost one when $\theta<1/2$. In
fact, as $\theta$ decreases, the most fertile particle is located progressively closer to the bulk
of the particle cloud. This prevents a comparison with processes that do not have rank-dependent
dynamics from giving a sharp bound.
To overcome this difficulty, we distinguish between the behavior of the front and that of the bulk
of the particle cloud. For the front, we use that the particles close to the rightmost one are only
slightly more fertile than it, while the behavior of the bulk is controlled using the hydrodynamic
limit. Combining these two approaches allows us to establish the desired upper bound.
\subsection{Related works}

A transition between pulled and pushed fronts has also been observed recently in some microscopic
models, with or without selection. In \cite{Tourniaire2024}, a modified version of the branching Brownian motion with absorption was
studied. In this process, particles move as Brownian motions with constant negative drift, are killed upon
reaching $0$, and branch at an enhanced rate $b/2$ in the interval $[0,1]$, with $b\ge1$, and
at rate $\frac12$ elsewhere (see \cite{Schertzer2025} for a smooth version of this branching rate).
There is a threshold $b_1>1$ such that the system is pulled for $b\in[1,b_1)$
and pushed for $b>b_1$.
In the Fleming--Viot process studied by Brunet and Derrida \cite{BrunetDerrida2026}, the particles
are relocated at the position of another
one after hitting zero, and the transition appears when the rate of jumps towards the absorbing site is lowered at the
site next to it. In both models the transition is produced by a spatial inhomogeneity near the origin. In the
Go-or-Grow process of Demircigil and Tomasevic \cite{DT25}, the rates depend instead on the rank of
each particle. The $K$ rightmost particles branch at rate one, while the others drift with
coefficient $\chi$. The fronts of its limiting equation are pulled for $\chi\le1$ and pushed for
$\chi>1$, and they investigate numerically the speed of the particle system for fixed $K$.

In \cite{Tourniaire2024,Schertzer2025}, an extra distinction between pushed fronts was proved,
which appears in the fluctuations of the process. This distinction was first predicted in
\cite{Birzu2018}, where fully pushed and semi-pushed fronts are distinguished for a stochastic
partial differential equation (for the model of \cite{Tourniaire2024}, it appears as a second threshold
$b_2>b_1$ where the system is semi-pushed for $b_1<b<b_2$ and fully pushed for
$b>b_2$). For such an equation, Etheridge, Forien, Hughes and
Penington \cite{Etheridge2026} recently proved a full fluctuation theorem in the fully pushed regime,
verifying a conjecture of \cite{Birzu2018}. This additional transition is expected to occur only for finite populations, since these fluctuations vanish in the large-population limit, where only the distinction between pulled and pushed fronts remains. Thus, an MSP for such models would reveal the transition between pulled and pushed fronts in the
limiting speed. 

However, to our knowledge, complete microscopic selection principles, have only been
proven for particle systems whose hydrodynamic limits have pulled fronts and in which the rightmost particle is the most fertile. The systems for which complete or partial selection principles are known differ mainly in how. In the model of \cite{Groisman2020} at rate one each particle chooses another one
uniformly at random, and the lower of the two jumps onto the higher. In the $(N,p)$-BBM of
\cite{GSL21}, the interaction takes place within uniformly chosen $k$-tuples, and a
probability $p$ on pairs of ranks in the tuple determines which particle jumps and onto which. In
the $(\psi,r,N)$-BBM of \cite{Mercer2026Branching}, particles branch at a time-dependent rate $r(t)$,
and each branching removes a particle chosen according to its rank through $\psi$, possibly one
above the branching particle. Finally, in the logistic branching Brownian motion with selection
(Log-BBM) \cite{BLF}, the population size is not fixed as births and competition are
decoupled, a competing pair removes its lower particle, and the population size follows a logistic
branching process. 

 We consider the $(3,\theta)$-BBM to be the simplest example of a rank-dependent jump process with
this type of phase transition (speed determined by the leading front or by the bulk), and its simplicity might help to understand, from a
phenomenological point of view as in \cite{Brunet2006}, how the fluctuations distinguish
semi-pushed from fully pushed fronts.

\subsection{Organization of the paper}
The paper is organized as follows. In Section~\ref{sec:model} we define the
$(3,\theta)$-BBM, and recall the hydrodynamic limit of \cite{GSL21}. In Section~\ref{sec:pde} we
recall the properties of the limiting equation that we use. In
Section~\ref{sec:main} we discuss our main result and describe the strategy of the proof. In
Section~\ref{sec:aux} we prove some  auxiliary results. Finally, in Section~\ref{sec:proof} we prove
Theorem~\ref{thm:main} and conclude with some open directions.

\section{The model and known results}\label{sec:model}

In \cite{GSL21} Groisman and Soprano-Loto introduce a family of processes which they call
$(N,p)$-BBM. In the $(N,p)$-BBM the population size is fixed and it behaves as follows: there are
$N$ particles moving as independent Brownian motions on the line, and at rate $\lambda N$ we choose
$k\le N$ particles uniformly at random. As opposed to \cite{GSL21}, in this work we count ranks from top to
bottom, and we write the ranks of the chosen particles as $\ell_1>\cdots>\ell_k$, so that $\ell_1$ is the rank of the lowest (in position) one of the tuple. At the same time, with probability $p(i,j)$ the
particle ranked $\ell_i$ jumps on top of the one ranked $\ell_j$. Here $p$ is a probability measure
on $\{(i,j):1\le i<j\le k\}$. For a spatial configuration $\boldsymbol\xi\in\mathbb R^N$, let 
\begin{equation}\label{eq:empirical}
	F_{\boldsymbol\xi}(x)=\frac1N\sum_{i=1}^N\mathds 1\{\xi(i)\le x\},\qquad  U^{\boldsymbol\xi}(x)=1-F_{\boldsymbol\xi}(x),\qquad x\in\mathbb R,
\end{equation}
the distribution function of
the associated empirical measure and its tail function respectively.
Let also $h_p:[0,1]\to\mathbb R$ be the function defined by
\begin{equation}\label{eq:hp}
	h_p(v)=\lambda\sum_{r=1}^{k-1}\hat p(r)\binom kr v^r(1-v)^{k-r},\qquad \hat p(r)=\sum_{i\le r}\sum_{j>r}p(i,j).
\end{equation}
Groisman and Soprano-Loto proved the
following hydrodynamic limit for this model.

\begin{theorem}[{\cite[Theorem~3.1]{GSL21}}]\label{thm:hdl}
	Fix $k\ge2$, $\lambda>0$ and a probability $p=(p(i,j))_{1\le i<j\le k}$. For every $N\ge k$, let
	$(Y^N_t)_{t\ge0}$ be the $(N,p)$-BBM with parameters $\lambda>0$ and $p$. Suppose that the initial
	distributions satisfy
	\[
	\lim_{N\to\infty}\big\|F_{Y^N_0}-V_0\big\|_\infty=0\quad\text{in probability},
	\]
	where $V_0$ is the distribution function of a probability on $\mathbb R$. Then, for every
	$t>0$,
	\begin{equation}\label{eq:hdl}
		\lim_{N\to\infty}\big\|F_{Y^N_t}-V(t,\cdot)\big\|_\infty=0\quad\text{in probability},
	\end{equation}
	where $V$ is the unique bounded solution of the equation
	\begin{equation}\label{eq:fkpp}
		\partial_tV=\tfrac12\,\partial_{xx}V-h_p(V),\qquad V(0,\cdot)=V_0 .
	\end{equation}
\end{theorem}
A particular instance of the $(N,p)$-BBM is the process that we call the $(3,\theta)$-BBM. The $3$ refers to the fact that, at
rate $\lambda N$, we choose $k=3$ particles uniformly at random, with ranks $\ell_1>\ell_2>\ell_3$. At this time, the lowest of the three (ranked $\ell_1$) jumps onto the highest (ranked $\ell_3$) with probability $\theta\in(0,1)$, and otherwise onto the middle one (ranked $\ell_2$) with
probability $1-\theta$. In the notation of \cite{GSL21}, this corresponds to
\[
p(1,3)=\theta,\qquad p(1,2)=1-\theta,\qquad p(2,3)=0 .
\]
We refer to the process $(\mathbf X^N_t)_{t\ge0}$, given by
$\mathbf X^N_t=\big(X^N_t(u),\,u\in\mathcal N\big)$ and described above, as the
\textbf{$(3,\theta)$-branching Brownian motion} with $N$ particles, jump rate $\lambda N$ and
parameter $\theta\in(0,1)$. Here, $\mathcal N$ is the set of particle labels, which are assigned at time zero and remain unchanged throughout the run, and $X^N_t(u)$ is the position at time $t$ of the particle $u\in\mathcal N$. In the remainder of the paper, we refer to this process as the
$(3,\theta)$-BBM, leaving the population size $N$ implicit.
Its infinitesimal generator acts on $f\in C^2_0(\BB R^N)$ as
\begin{equation}\label{eq:gen3theta}
	\begin{split}
		\CAL Lf(\mathbf x)={}&\frac12\sum_{i=1}^N\partial^2_{x_i}f(\mathbf x)
		+\frac{\lambda}{(N-1)(N-2)}\sum_{\substack{i,j,k\\ \text{distinct}}}
		\Big[\theta\big(f(\varPsi^{\max}_{i,j,k}(\mathbf x))-f(\mathbf x)\big)\\
		&+(1-\theta)\big(f(\varPsi^{\mathrm{med}}_{i,j,k}(\mathbf x))-f(\mathbf x)\big)\Big],
	\end{split}
\end{equation}
where, writing $m^*=\argmin(x_i,x_j,x_k)$ for $x_i,x_j,x_k\in\mathbb R$,
\[
\varPsi^{\max}_{i,j,k}(\mathbf x)(m)=
\begin{cases}
	\max\{x_i,x_j,x_k\} & \text{if }m=m^*,\\
	x_m & \text{otherwise},
\end{cases}
\qquad
\varPsi^{\mathrm{med}}_{i,j,k}(\mathbf x)(m)=
\begin{cases}
	\operatorname{med}\{x_i,x_j,x_k\} & \text{if }m=m^*,\\
	x_m & \text{otherwise}.
\end{cases}
\]
Namely, given three labels, $\varPsi^{\max}_{i,j,k}$ moves the particle with the smallest position
onto the largest one, and $\varPsi^{\mathrm{med}}_{i,j,k}$ moves it onto the middle one.

We can then find an explicit form for $h_p$ in \eqref{eq:hp} (we will write $h_\theta$ or $h_\rho$ instead to match the dependency on $\theta$ or $\rho$). For the $(3,\theta)$-BBM,
$\hat p(1)=1$ and $\hat p(2)=\theta$, so the reaction term in \eqref{eq:fkpp} is
\[
h_\theta(V)=3\lambda\,V(1-V)^2+3\lambda\theta\,V^2(1-V)=3\lambda\,V(1-V)\big(1-(1-\theta)V\big).
\]
The tail function $U:=1-V$, that is, the fraction of particles to the right of $x$, then solves
\[
\partial_tU=\tfrac12\,\partial_{xx}U+3\lambda\,U(1-U)\big(\theta+(1-\theta)U\big).
\]
In the rest of the paper we take $\lambda=\frac1{3}$ and $\rho=\frac{1-\theta}\theta\in (0,\infty)$. With these choices, the reaction term becomes
$\frac1{\rho+1}\,U(1-U)(1+\rho U)$. For this equation we have the following direct consequence of Theorem \ref{thm:hdl}.

\begin{corollary}\label{cor:hdl}
	Let $\theta\in(0,1)$, $\rho=\frac{1-\theta}\theta$, and let
	$(\mathbf X^N_t)_{t\ge 0}$ be the $(3,\theta)$-BBM. Suppose that
	\[
	\lim_{N\to\infty}\big\|U^{\mathbf X^N_0}-U_0\big\|_\infty=0\quad\text{in probability},
	\]
	where $U_0$ is the tail function of a probability on $\mathbb R$. Then, for every $t>0$,
	\[
	\lim_{N\to\infty}\big\|U^{\mathbf X^N_t}-U(t,\cdot)\big\|_\infty=0\quad\text{in probability},
	\]
	where $U$ is the unique bounded solution of
	\begin{equation}\label{eq:hydro}
		\partial_tU=\tfrac12\,\partial_{xx}U+\tfrac1{\rho+1}\,U(1-U)(1+\rho U),\qquad U(0,\cdot)=U_0 .
	\end{equation}
\end{corollary}

\section{The hydrodynamic equation}\label{sec:pde}

Consider the reaction--diffusion equation
\begin{equation}\label{eq:rd}
	\partial_tu=\tfrac12\partial_{xx}u+G(u),
\end{equation}
where $G\in C^1([0,1])$ satisfies
\begin{equation}\label{eq:Fcond}
	G(0)=G(1)=0,\qquad G(u)>0\ \text{ for }u\in(0,1),\qquad G'(0)>0,\qquad G'(1)<0 .
\end{equation}
A travelling front with speed $c$ is a solution of the form $u(t,x)=w(x-ct)$ with
$w(-\infty)=1$, $w(+\infty)=0$ and $0\le w\le1$. The profile $w$ then solves
$\frac12w''+cw'+G(w)=0$. Hadeler \& Rothe \cite{HadelerRothe1975} showed that traveling fronts
exist if and only if $c\ge c^*$, for a finite minimal speed $c^*>0$, and that the fronts are
monotone. The minimal speed has the characterization
\begin{equation}\label{eq:varc0}
	c^*=\inf_g \sup_{0<u<1}\Big(g'(u)+\frac{G(u)}{2g(u)}\Big),
\end{equation}
where the infimum runs over all $g\in C^1([0,1])$ with $g(0)=0$, $g'(0)>0$ and $g>0$ on $(0,1)$.
Letting $u\to0$ gives a lower bound, and taking $g(u)=\kappa u$ and optimizing over
$\kappa>0$ gives an upper bound, as follows
\begin{equation}\label{eq:c0bounds}
	\sqrt{2G'(0)} \le c^* \le \sqrt{2L},\qquad L:=\sup_{0<u<1}\frac{G(u)}u .
\end{equation}
If, in addition, $G$ satisfies $G(u)\le G'(0)\,u$ on $[0,1]$ (the KPP condition), then
$c^*=\sqrt{2G'(0)}$. In general, a front is called \emph{pulled} if $c^*=\sqrt{2G'(0)}$, that is,
if the speed of the nonlinear equation coincides with the speed of its linearization at $u=0$.
The KPP condition is sufficient for the front to be pulled, but not necessary. Indeed, $c^*$ can
be equal to $\sqrt{2G'(0)}$ even when $G(u)>G'(0)\,u$ for some $u$, and we call such fronts
\emph{pulled but non-KPP} in the rest of the paper. If instead $c^*>\sqrt{2G'(0)}$, the front is
called \emph{pushed}. In particular, for $G_\rho(u)=\tfrac1{\rho+1}\,u(1-u)(1+\rho u)$, the equation
\begin{equation}\label{eq: hydro}
	\partial_tu=\tfrac12\partial_{xx}u+G_\rho(u)
\end{equation}
has a travelling front, unique up to translation, for every $c\ge c^{*}_\rho$, where
\cite{AronsonWeinberger1978,HadelerRothe1975}
\begin{equation}\label{eq: cstar}
	c^{*}_\rho=
	\begin{cases}
		\sqrt{\dfrac{2}{1+\rho}}, & \rho\le2,\\[3pt]
		\dfrac{\rho+2}{2\sqrt{\rho(1+\rho)}}, & \rho>2.
	\end{cases}
\end{equation}
In this case, the front is pulled  for $\rho\le2$ ($\theta\ge\frac13$) and pushed for $\rho>2$ ($\theta<\frac13$). Beyond existence of travelling waves, a particular speed is selected depending on the initial
condition. Indeed, for $\mu>0$ and $c>0$, the function $e^{-\mu(x-ct)}$ solves $\partial_tu=\tfrac12\partial_x^2u+\tfrac1{\rho+1} u$ (the linearization of
\eqref{eq: hydro} at $u=0$), if and only if
\begin{equation}\label{eq:disp}
	c=c_\rho(\mu):=\frac\mu2+\frac1{(1+\rho)\mu}.
\end{equation}
Thus $c_\rho(\mu)$ is the speed of an exponential tail of rate $\mu$ when the nonlinear part of
the reaction is neglected. Let $\mu^*_\rho$ be the smallest $\mu$ with $c_\rho(\mu)=c^{*}_\rho$,
that is, 
\[
\mu^*_\rho=
\begin{cases}
	\sqrt{\dfrac{2}{1+\rho}}, & \rho\le2,\\
	\dfrac{2}{\sqrt{\rho(1+\rho)}}, & \rho>2.
\end{cases}
\]
Let $w_c$ denote the traveling wave of speed $c\ge c^*_\rho$. If $u(0,x)$ decays like $e^{-\mu x}$ with $\mu\in (0,\mu^*_\rho)$ then $c_\rho(\mu)>c^*_\rho$ and $u(t,c_\rho(\mu)t+z)\to w_{c_\rho(\mu)}(z)$
\cite{Bramson1983,Rothe1978,Uchiyama1978}. If $u(0,x)\le Ke^{-\mu x}$ for some $K>0$ and $\mu\in(\mu^*_\rho,\infty)$, then $u(t,m(t)+z)\to w_{c^*_\rho}(z)$ as $t\to \infty$,
where:
\begin{itemize}
	\item If $\rho\le1$ ($\theta\ge\frac12$): $m(t)=c^*_\rho\,t-\frac{3}{2\mu^*_\rho}\,\log t+O(1)$
	\cite{Bramson1983}.
	\item If $1<\rho<2$ ($\frac13<\theta<\frac12$): the same $m(t)$, if moreover $u(0,x)$
	vanishes for large $x$ and satisfies the steepness condition of
	\cite[Theorem~1.3(i)]{AnHendersonRyzhik2023}; see also \cite{Giletti2022}.
	\item If $\rho=2$ ($\theta=\frac13$): $m(t)=c^*_\rho\,t-\frac{1}{2\mu^*_\rho}\,\log t+O(1)$,
	under the same assumptions \cite[Theorem~1.3(ii)]{AnHendersonRyzhik2023}.
	\item If $\rho>2$ ($\theta<\frac13$): $m(t)=c^*_\rho\,t+O(1)$ \cite{Stokes1976,Rothe1981}.
\end{itemize}
Furthermore, the behavior of the traveling wave $w_c$ near $u=0$ (i.e.\ as $z\to\infty$) is
known explicitly. For $c\ge c_\rho^*$, let $\mu_-(c)\le\mu_+(c)$ be the two solutions of
$c_\rho(\mu)=c$, namely $\mu_\pm(c)=c\pm\sqrt{c^2-2/(1+\rho)}$. Then, as $z\to\infty$
\cite{GGHR12},
\[
w_c(z)\sim
\begin{cases}
	A\,e^{-\mu_-(c)z}, & c>c^*_\rho,\\[2pt]
	(Az+B)\,e^{-\mu_-(c)z}, & c=c^*_\rho,\ \rho\le2,\\[2pt]
	A\,e^{-\mu_+(c)z}, & c=c^*_\rho,\ \rho>2,
\end{cases}
\]
where $\mu_-(c^*_\rho)=\mu^*_\rho$ in all cases, $\mu_+(c^*_\rho)=\mu^*_\rho$ for $\rho\le2$, and
$\mu_+(c^*_\rho)=\rho/\sqrt{\rho(1+\rho)}$ for $\rho>2$. Here $A>0$ in the first and third cases. In the
second case $A\ge0$, with $B>0$ if $A=0$.

\subsection{Quantiles of solutions to \texorpdfstring{\eqref{eq: hydro}}{the hydrodynamic equation}}\label{subsec:expdata}

In this subsection we introduce the $\delta$-quantile of a tail function, which we use later to
locate the bulk of the particle system, and we show that, for the initial condition
$\min(1,e^{-\mu y})$ with $\mu\ge\mu^*_\rho$, the $\delta$-quantiles of the solution of
\eqref{eq: hydro} advance at speed at most $c^*_\rho$ (Lemma~\ref{lem:pde}).

 For $\delta\in(0,1)$, we define the \emph{$\delta$-quantile} of a function $F$ as
	\[
	\mathcal Q_\delta(F):=\inf\{y\in\BB R\colon F(y)<\delta\}.
	\]
	In particular, for a configuration $\mathbf x\in\BB R^N$ with tail function
	$U^{\mathbf x}(y):=\frac1N\#\{i\colon x_i>y\}$, we write
	$\mathcal Q_\delta(\mathbf x):=\mathcal Q_\delta(U^{\mathbf x})$.
\begin{remark}\label{rem:quant}
	Let $x_{(1)}\ge\dots\ge x_{(N)}$ be the coordinates of $\mathbf x$ in decreasing order.
	For every $y\in\BB R$, $U^{\mathbf x}(y)<\delta$ if and only if fewer than $\delta N$
	coordinates exceed $y$, that is, at most $\lceil\delta N\rceil-1$ of them, which holds if
	and only if $y\ge x_{(\lceil\delta N\rceil)}$. Hence, $
	\mathcal Q_\delta(\mathbf x)=x_{(\lceil\delta N\rceil)},
	$
	the $\lceil\delta N\rceil$-th largest coordinate. Moreover, for every $y\in\BB R$,
	\begin{equation}\label{eq:quantile}
		\mathcal Q_\delta(\mathbf x)>y\iff U^{\mathbf x}(y)\ge\frac{\lceil\delta N\rceil}N .
	\end{equation}
	Since a tail function $F$ is non-increasing, then equivalently $\mathcal Q_\delta(F)=\sup\{y\colon F(y)\ge\delta\}$.
\end{remark}

By \cite[Theorem~A.2]{GSL21}, \eqref{eq: hydro} has a unique bounded classical solution $u$, so
$u(s,\cdot)$ is continuous for $s>0$. By \cite[Theorem~3.1]{GSL21}, $u(s,\cdot)$ is a uniform limit
of empirical tail functions; therefore it is non-increasing, with $u(s,y)\to1$ as $y\to-\infty$
and $u(s,y)\to0$ as $y\to\infty$. These properties ensure that, for $s>0$, the quantile
$\mathcal Q_\delta(u(s,\cdot))$ is a well-defined real number and, by continuity,
$u\big(s,\mathcal Q_\delta(u(s,\cdot))\big)=\delta$. Hence, if
$E_\delta(s):=\{y\in\BB R\colon u(s,y)=\delta\}$ denotes the $\delta$-level set of $u$ defined in
\cite{HamelNadin2012}, then
\[
\mathcal Q_\delta(u(s,\cdot))=\max E_\delta(s).
\]
If, in addition, $u(s,\cdot)$ is strictly decreasing, then
$E_\delta(s)=\{\mathcal Q_\delta(u(s,\cdot))\}$. In the following we recall two definitions that can be found in \cite{HamelNadin2012}
\begin{definition}[{\cite[Definition~1.1]{HamelNadin2012}}]
	A function $u_0\in L^\infty(\BB R)$ is \emph{front-like} if $0\le u_0(x)\le1$ for a.e.\
	$x\in\BB R$ and there exist $x_-\in\BB R$ and $\sigma>0$ such that $u_0(x)\ge\sigma$ for
	a.e.\ $x<x_-$ and
	\[
	\lim_{x\to+\infty}\|u_0\|_{L^\infty(x,+\infty)}=0.
	\]
\end{definition}
\begin{definition}[{\cite[Definition~1.2]{HamelNadin2012}}]
	For a given front-like function $u_0$, we define the minimal and maximal spreading speeds
	$\underline c(u_0)$ and $\overline c(u_0)$ of the solution $u$ of \eqref{eq: hydro} with
	$u(0,\cdot)=u_0$ as
	\begin{align*}
	\underline c(u_0)&=\sup\Big\{c\in\BB R\colon \inf_{x\le ct}u(t,x)\to1\ \text{as }t\rightarrow+\infty\Big\},\\
	\overline c(u_0)&=\inf\Big\{c\in\BB R\colon \sup_{x\ge ct}u(t,x)\to0\ \text{as }t\rightarrow+\infty\Big\}.
	\end{align*}
\end{definition}

\begin{lemma}\label{lem:pde}
	For every $\rho>0$, let $\mu\ge\mu^*_\rho$ and $\delta\in(0,1)$, and let $u$ solve \eqref{eq: hydro} with
	$u_0(y) := u(0,y)=\min(1,e^{-\mu y})$. For every $\eta>0$ there is $s_0=s_0(\eta,\delta,\mu)$ such
	that $\mathcal Q_\delta\big(u(s,\cdot)\big)\le(c^*_\rho+\eta)s$ for all $s\ge s_0$.
\end{lemma}

\begin{proof}
	The initial condition $u_0(y)$ is front-like, and its decay rate $\mu$ is at least the threshold
	$\mu^*_\rho$ ($\lambda^*$ in \cite[(1.7)]{HamelNadin2012}). Hence, by
	\cite[Section~2]{HamelNadin2012}, $\overline c(u_0) = c^*_\rho$,
	 that is,
	\[\sup_{x\ge(c^*_\rho+\eta)s}u(s,x)\to0\, \text{as} \, s\to\infty \, \text{for every}\, \eta>0.\] 
	Since
	$\delta>0$, there is $s_0$ such that $u(s,x)<\delta$ for all $x\ge(c^*_\rho+\eta)s$ and $s\ge s_0$.
	In particular, $(c^*_\rho+\eta)s$ belongs to $\{y\colon u(s,y)<\delta\}$, whose infimum is
	$\mathcal Q_\delta(u(s,\cdot))$, so $\mathcal Q_\delta(u(s,\cdot))\le(c^*_\rho+\eta)s$ for all
	$s\ge s_0$.
\end{proof}


\section{Discussion of the main result and strategy of the proof}\label{sec:main}

\begin{figure}[ht]
	\centering
	\begin{subfigure}[b]{0.48\linewidth}
		\centering
		\includegraphics{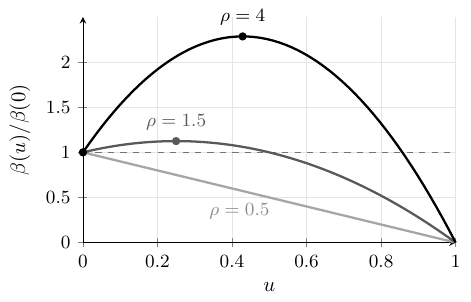}
		\caption{Fertility $\beta(x)$ relative to the top particle,
			for different values of $\rho$. }
		\label{fig:rates}
	\end{subfigure}\hfill
	\begin{subfigure}[b]{0.48\linewidth}
		\centering
		\includegraphics{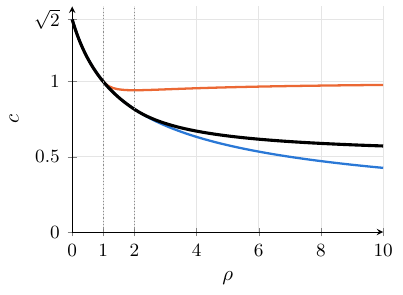}
		\caption{The speeds $\sqrt{2\beta_{\max}}$ (orange), $\sqrt{2\beta(0)}$
			(blue) and $c^*_\rho$ (black).}
		\label{fig:speeds}
	\end{subfigure}
	\caption{Fertility profiles (a) and speeds (b) of the $(3,\theta)$-BBM.}
	\label{fig:rates-speeds}
\end{figure}

Theorem~\ref{thm:main} represent a so-called \emph{microscopic weak selection principle}, in the sense that, as opposed to the hydrodynamic equation
\eqref{eq: hydro} that does not have a single speed (as recalled in
Section~\ref{sec:pde}), the asymptotic speed of the $(3,\theta)$-BBM
does not depend on the initial configuration and it converges to the minimal traveling wave speed of the hydrodynamic limit.
This is due to the fact that any initial profile is cut at the level $\frac1N$, then at fixed $N$ the heavy initial tail is forgotten, and the speed is
selected by the dynamics alone. 
\begin{remark}
	The order of the limits $N\to\infty$ and $t\to\infty$ is essential to obtain the microscopic weak selection principle. Indeed, take $\mu<\mu^*_\rho$ and
	$x_{(i)}=\mu^{-1}\log(N/i)$, $1\le i\le N$, whose empirical tail function converges uniformly to
	$\min(1,e^{-\mu y})$. For $\delta\in(0,1)$ and fixed $t$, Theorem~\ref{thm:hdl} and the strict
	monotonicity of $u(t,\cdot)$ give $\mathcal Q_\delta(\mathbf X^N_t)\to\mathcal Q_\delta(u(t,\cdot))$
	in probability as $N\to\infty$, and $\mathcal Q_\delta(u(t,\cdot))/t\to c_\rho(\mu)$ as
	$t\to\infty$ (Section~\ref{sec:pde}). Then
	\[
	\lim_{t\to\infty}\lim_{N\to\infty}\frac{\mathcal Q_\delta(\mathbf X^N_t)}t=c_\rho(\mu)
	>c^*_\rho .
	\]
\end{remark}
\begin{remark}
Upper bounds on the asymptotic speed are usually proven by comparison with a branching process
without selection or saturation. In \cite[Section~3]{Bramson1986}, the system is dominated by
branching random walks, obtained by removing the exclusion constraint. For continuous Brownian particle systems, the comparison is
with a branching Brownian motion \cite{Groisman2020, BLF, GSL21}. These tools are still valid in this setting but they do not give sharp bounds. Only when $\rho\le 1$, which corresponds to the KPP condition mentioned in Section \ref{sec:pde} (that is, the particles in the leading front are most fertile one) this comparison gives a sharp bound. For $\rho>1$ this is no longer true. Indeed,
in the time scale of \eqref{eq: hydro}\footnote{For a particle $w$ with $j$ particles above it, $\beta_N(j)$ (see \eqref{eq: beta_N}) is the rate at which $w$ receives copies. If $j/N\to x$ as $N\to\infty$, then $x$ is the limiting proportion of particles above $w$, and $\beta_N(j)\to\beta(x)$.}, a particle at depth $x$, that
is, with a fraction $x$ of the particles above it, receives copies at rate
\begin{equation}\label{eq: beta}
	\beta(x)=\frac{(1-x)\big[1+(2\rho-1)x\big]}{1+\rho}.
\end{equation}
For $\rho\le1$,
$\beta_{\max}:=\max_{x\in[0,1]}\beta(x)$ is attained at the top, that is,
$\beta_{\max}=\beta(0)=\frac1{1+\rho}$. For $\rho>1$, $\beta$ is maximal at depth
\[
x^*=\frac{\rho-1}{2\rho-1},\qquad \beta_{\max}=\frac{\rho^2}{(1+\rho)(2\rho-1)}>\beta(0)
\]
(Figure~\ref{fig:rates}). So only for $\rho\le 1$ a comparison with a BBM with branching rate $\frac1{1+\rho}$ (the rate
at which the top particle in the ($3,\theta$)-BBM receives copies) would be enough for an upper bound. For $\rho>1$ one can use instead a BBM in which every particle branches at rate
$\beta_{\max}$, but its speed $\sqrt{2\beta_{\max}}$ is strictly larger than $c^*_\rho$. For
$1<\rho\le2$, $c^*_\rho$ equals the speed $\sqrt{2/(1+\rho)}$ of the first BBM, and for $\rho>2$
it lies strictly between the two speeds (Figure~\ref{fig:speeds}). So, for $\rho>1$, a proof of
the upper bound must control the excess fertility coming from the bulk.
\end{remark}

\subsection{Strategy of the proof}\label{sec:strategy}

The main idea of the proof is to show that, for fixed $N$ large enough, an exponential
additive functional of the configuration seen in a moving frame slightly faster than the minimal
speed is bounded in expectation for all times. 

In order to make clear the strategy of the proof, we apply the method briefly to a free BBM with
binary branching at rate $1/(\rho+1)$. Let $\mathbf X_t:=\{X_t(u), u\in \mathcal{N}_t\}$ be a branching Brownian
motion started from a single particle at the origin, where $\mathcal{N}_t$ is the set of particles
alive at time $t$ and $X_t(u)$ are their positions. For $\mu>0$ we define an exponential functional
$S_{\mu}$ of $\mathbf X$ as follows
\[S_\mu(t):=\sum_{u\in \mathcal N_t}e^{\mu X_t(u)}.\]
For $c:= c_{\rho}(\mu) + \varepsilon$, with $\varepsilon>0$ we define also $W_t:=S_\mu(t)e^{-\mu ct}$ and $y(t):=\mathbb EW_t$. The
functional $W_t$ is $S_\mu$ seen in a frame moving at speed $c$, which can also be understood as
adding a drift $-c$ to each particle. 
\begin{remark}
For $c=c_\rho(\mu)$, $(W_t)_{t\ge 0}$ is the additive martingale of the
BBM. Neveu \cite{Neveu1988} and Harris \cite{Harris1999} used it to study the traveling waves of
the FKPP equation through the BBM. Neveu proved, using mainly the branching property of the BBM, that
this martingale converges almost surely to a limit which is positive if $\mu<\sqrt{2/(1+\rho)}$ and
zero otherwise. For the upper bound on the speed the martingale property is
enough, since for $c>c_\rho(\mu)$ it gives $y(t)=e^{-\mu\varepsilon t}\to0$. For processes with
interactions between particles the branching property is not available, $(W_t)_{t\ge 0}$ is in general not a
martingale for any $c$, and $y(t)$ has to be bounded by other means.	
\end{remark}
Let $\mathcal{G}$ be the generator of the BBM $(\mathbf X_t)_{t\ge 0}$. The function $S_{\mu}$ does not belong to the domain of $\mathcal G$ but nonetheless a formal calculation gives
\begin{equation}\label{eq: genBBM}
	\mathcal GS_\mu=\Big(\frac{\mu^2}2+\frac1{\rho+1}\Big)S_\mu=\mu\,c_\rho(\mu)\,S_\mu .
\end{equation}
Since $S_{\mu}$ is unbounded, we might apply Dynkin's formula to a suitably localized process. Then the following identity is obtained by letting the localization level tend to infinity and using the finiteness of $y(t)$
\begin{equation}\label{eq: dynkinBBM}
	y(t)-y(r)=-\int_r^t\kappa\,y(s)\,ds\qquad\text{for }0\le r\le t,
\end{equation}
where $\kappa:=\mu\varepsilon>0$.
	Hence $y(t)=y(0)e^{-\kappa t}\le y(0)$. Finally,
	Jensen's inequality gives
	\[
	\mathbb E\max_{u\in\mathcal{N}_t}X_t(u)\le\frac1\mu\log\mathbb E\,S_\mu(t)
	=ct+\frac1\mu\log y(t)\le ct+\frac1\mu\log y(0).
	\]
	Taking $\mu=\sqrt{2/(\rho+1)}$, and letting $\varepsilon \rightarrow 0$ gives the upper bound for the BBM.

For the $(3,\theta)$-BBM we define instead the
averaged exponential functional
\[S_\mu(t):=\frac{1}{N}\sum_{u\in\mathcal{N}}e^{\mu X^N_t(u)},\]
and define $W_t$ and $y(t)$ as before.
By Lemma~\ref{lem:dynkin}, we have 
$\mathcal LS_\mu=\mu c_{\rho}(\mu)S_\mu+R_\mu$, where $\mathcal{L}$ is the generator of $(\mathbf X^N_t)_{t\ge 0}$ as defined in \eqref{eq:gen3theta}.
This resembles the expression \eqref{eq: genBBM} for the free BBM, plus a correction $R_\mu$ coming
from the jumps. The term $R_\mu$ collects, for each particle, the excess of its net growth rate (rate of receiving
copies minus rate of removal) over that of the right-most particle, weighted by $e^{\mu x_i}$. For $\rho\le 1$, $R_{\mu}\le 0$, and the previous analysis for the free BBM applies and we can
conclude. This is no longer true for $\rho>1$. In this regime there is layer of particles just below the top whose excess net growth rate over that of the right-most particle is positive, which can make $R_\mu$ positive depending on particular configurations. We have to use where the fertile
particles are in order to find a sharp upper bound.

For the BBM we had $y'=-\kappa\,y$ (which is the equation in \eqref{eq: dynkinBBM} in differential form). For $\rho>1$ we will show that, for suitable constants $\delta$,
$\mathfrak s'$ and $m$,
\begin{equation}\label{eq:strategy-delay}
	y'(t)\le-(\kappa-2\delta_N)\,y(t)+m\,y(t-\mathfrak s'),\qquad t\ge\mathfrak s',
	\qquad\text{with }m<\kappa-2\delta_N
\end{equation}
 (in the proof this inequality is used in integrated form). Compared with the BBM there are two changes: the decay rate in this case is $\kappa-2\delta_N$ ($\delta_N$ is defined below), and a new term feeds $y$ at time $t$ with a fraction $m$ of its value a time $\mathfrak s'$
earlier. This forces $y$ to stay bounded for all $t$ (this is proved in Lemma~\ref{lem:delay}, a version of Halanay's inequality) and from there we can conclude. It remains to explain where the two changes come
from.

\begin{figure}[ht]
	\centering
	\includegraphics{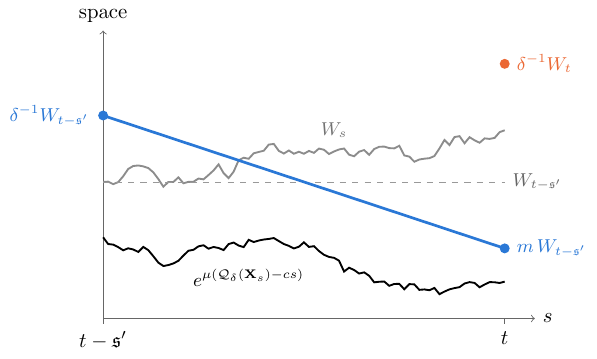}
	\caption{The functionals $W_s=S_\mu(\mathbf X^N_s)e^{-\mu cs}$ (in grey) and
		$e^{\mu(\mathcal Q_\delta(\mathbf X^N_s)-cs)}$ (in black) on the window $[t-\mathfrak s',t]$.  The two dots are upper bounds for the black curve at time
		$t$. The orange one $\delta^{-1}W_t$, obtained from the configuration at time $t$ alone and the blue one obtained from the
		configuration at time $t-\mathfrak s'$; it starts at $\delta^{-1}W_{t-\mathfrak s'}$ and decreases roughly like
		$e^{-\mu\varepsilon\mathfrak s'/2}$, ending at $m\,W_{t-\mathfrak s'}$ with $m$ as in \eqref{eq:strategy-delay}.}
	\label{fig:two-bounds}
\end{figure}

\medskip\noindent
\emph{The Front vs Bulk.}
 Fix a small $\delta\in(0,1)$ and let $\mathcal Q_\delta(\mathbf x)$ be the
position of the $\lceil\delta N\rceil$-th highest particle. Their extra fertility
therefore contributes at most $2\delta_N S_\mu(\mathbf x)$ to $R_\mu(\mathbf x)$ with $\delta_N:=\frac{\delta N}{N-2}$. The other particles lies at or below $\mathcal Q_\delta(\mathbf x)$, so its weight is at most
$e^{\mu\mathcal Q_\delta(\mathbf x)}$. Hence
\[
R_\mu(\mathbf x)\le2\delta_N\,S_\mu(\mathbf x)+e^{\mu\mathcal Q_\delta(\mathbf x)},
\]
and a similar analysis as for \eqref{eq: dynkinBBM} gives
\[
y'(t)\le-(\kappa-2\delta_N)\,y(t)+\mathbb E\,e^{\mu(\mathcal Q_\delta(\mathbf X_t)-ct)} .
\]
At time $t$ itself, the last term cannot be bounded by a small multiple of $y(t)$. For every
configuration $\mathbf x$, the $\lceil\delta N\rceil$ highest particles lie at or above
$\mathcal Q_\delta(\mathbf x)$, so $e^{\mu\mathcal Q_\delta(\mathbf x)}\le\delta^{-1}S_\mu(\mathbf x)$ (see Figure \ref{fig:two-bounds}),
and this bound is nearly attained by the extremal configuration in which the $\lceil\delta N\rceil$
highest particles sit at one point and the others are far below. Since $\delta^{-1}$
is much larger than $\kappa-2\delta_N$, we cannot conclude anything from this.

\medskip\noindent
\emph{The past controls the bulk through the hydrodynamic limit.} For each fixed time $s$, when $N$
is large, the fraction of particles to the right of $y$ at time $s$ is close to $U(s,y)$
(Theorem~\ref{thm:hdl}), the solution of \eqref{eq: hydro}, provided the initial empirical profiles
converge. Furthermore, for initial profiles that decay fast enough, the level sets of $U$ advance at speed close
to $c^*_{\rho}$ (Lemma~\ref{lem:pde}). This approximation holds for each fixed $s$ as $N\to\infty$,
but not uniformly in $s$ for a fixed $N$. Since we need bounds that are uniform in $t$ for a fixed
$N$, we cannot follow the bulk on the whole interval $[0,t]$. We follow it only on the window
$[t-\mathfrak s',t]$, of fixed length $\mathfrak s'$.

The configuration at time $t-\mathfrak s'$ is dominated by a deterministic
configuration shifted by a quantity that depends only on $S_\mu$ at time $t-\mathfrak s'$. More precisely, the
$j$-th particle is at most \[M_\mu+\mu^{-1}\log(N/j),\qquad M_\mu=\mu^{-1}\log S_\mu(\mathbf X^N_{t-\mathfrak s'}).\]
Then, the configuration at time $t$ is dominated by the process started
from the reference configuration $\big(\mu^{-1}\log(N/j)\big)_{j}$, run for a time $\mathfrak s'$ and
shifted by $M_\mu$.  Taking an appropriate $\mu\ge\mu^*_\rho$, we first choose
$\mathfrak s'$ so that $\mathcal Q_\delta(U(\mathfrak s',\cdot))\le(c^*_\rho+\varepsilon/2)\mathfrak s'$,
where $U$ is the solution with this initial profile (Lemma~\ref{lem:pde}), and then $N_0(\mathfrak s')$ such that,
for $N\ge N_0(\mathfrak s')$, the $\delta$-quantile of the reference process at time $\mathfrak s'$ is below $\mathcal Q_\delta(U(\mathfrak s',\cdot))$ (Proposition~\ref{lem:expmoment}).
Hence, in expectation, the bulk at time $t$ is at most $M_\mu+(c^*_\rho+\varepsilon/2)\mathfrak s'$. In terms of $W$, this gives
$e^{\mu(\mathcal Q_\delta(\mathbf X^N_t)-ct)}\lesssim e^{-\mu\varepsilon\mathfrak s'/2}\,W_{t-\mathfrak s'}$ (see Figure \ref{fig:two-bounds}),
which is the delayed term in the inequality for $y$.
\begin{remark}\label{rem:gogrow}
	For the Go-or-Grow process \cite{DT25}, Demircigil and Tomasevic conjecture that in the finite population regime the process spreads linearly with speed $\sigma^K$ and that as the population go to infinity then $\sigma^K\to \sigma^*$ with 
	\[
	\sigma^*=
	\begin{cases}
		\chi+\dfrac1\chi, & \text{if } \chi>1,\\[6pt]
		2, & \text{if } \chi\le1.
	\end{cases}
	\]
	If we assume that $\sigma^K$ exists, then the previous method gives a sharp upper bound.
	Indeed, let $X^{i}_t$ be the position of the particle labeled $i$ and $V^K_t$ the set of labels of individuals at time $t$. For $\alpha>0$ let
	$S_\alpha(t):=\sum_{i\in V^K_t}e^{\alpha X^i_t}$. A Grow
	particle contributes $(\alpha^2+1)e^{\alpha x}$ to $\mathcal LS_\alpha$, and a Go particle contributes
	$(\alpha^2+\alpha\chi)e^{\alpha x}$, so
	\[
	\mathcal LS_\alpha\le\max\big(\alpha^2+1,\ \alpha^2+\alpha\chi\big)\,S_\alpha .
	\]
	Using Dynkin's formula and Gr\"onwall's inequality, then for the $K$-th particle from the right we have
	\[\BB E\big(X^{(K)}_t\big)\le\frac1\alpha\log\BB E\big(S_\alpha(t)\big)
	\le\max\big(\alpha+\frac1\alpha,\ \alpha+\chi\big)\,t+\frac1\alpha\log S_\alpha(0),\] hence
	\[
	\limsup_{t\to\infty}\frac1t\,\BB E\big(X^{(K)}_t\big)\le\min_{\alpha>0}\max\Big(\alpha+\frac1\alpha,\ \alpha+\chi\Big)=\sigma^*
	\qquad\text{for every }K .
	\]
	The minimum is attained at $\alpha=1$ if $\chi\le1$, and at $\alpha=1/\chi$ if $\chi>1$.
\end{remark}

\section{Auxiliary Lemmas}\label{sec:aux}
\subsection{Graphical construction and comparison lemmas}\label{sec:construction}

For a configuration
$\mathbf x\in\BB R^N$ and $i\in\{1,\dots,N\}$, let $\sigma_{\mathbf x}(i)$ be the label of the
$i$-th largest coordinate of $\mathbf x$, (we broke ties using the order of labels), and similarly $\sigma^{-1}_{\mathbf x}(u)$ is the rank of the particle labeled $u$.
For every $N\ge 3$, we use the following three elements: a random initial configuration
$\boldsymbol{\xi}_0^N\in\mathbb{R}^N$, an $N$-dimensional Brownian motion 
\begin{equation}\label{eq: BMs}
	\mathbf{B}^N=\bigl(B_t^N(1),\ldots,B^N_t(N)\bigr)_{t\ge0},
\end{equation}
and a marked Poisson process
\begin{equation}\label{eq: markPoiss}
	\mathbf P^N : = (T^N,\mathbf{S}^N,R^N)
	=\bigl\{(T_n^N,\mathbf{S}_n^N,R_n^N):n\in\mathbb N\bigr\}.
\end{equation}
The points $T_1^N<T_2^N<\cdots$ form a Poisson point process of intensity $\lambda N$ on
$[0,\infty)$ and represent the jumping times. The marks $\mathbf{S}_1^N,\mathbf{S}_2^N,\ldots$ are
independent, uniformly chosen triple of ranks in $\{1,\ldots,N\}$. Finally, $R_n^N$
is a Bernoulli variable with $\mathbb P(R^N_n=1)=\theta$, independent of $\mathbf S^N_n$. For fixed
$N$, all these elements are independent. 
We can build the $(3,\theta)$-BBM $\mathbf{X}^N=\{\mathbf{X}^N_t:t\ge0\}$ as a deterministic
function of $\mathbf B^N$, the marked Poisson process and $\boldsymbol{\xi}_0^N$ as follows. 
Set $\mathbf X^N_0=\boldsymbol\xi_0^N$ and $T^N_0=0$. 
Assume that $\mathbf{X}^N$ has been
constructed up to time $T_{n-1}^N$.
Between jumps each particle keeps its label and is
driven by the coordinate of $\mathbf B^N$ given by its rank at the last jump, so for  $T^N_{n-1}\le t<T^N_n$ with $n\ge 1$
\[
X^N_t(u)=X^N_{T^N_{n-1}}(u)+B^N_{t}(r_{n-1}(u))-B^N_{T^N_{n-1}}(r_{n-1}(u)),
\qquad r_{n-1}(u):=\sigma^{-1}_{\mathbf X^N_{T^N_{n-1}}}(u),\,\qquad u\in\mathcal{N}.
\]
Thus, between two jumps, the particle of rank $k$ at the last jump time follows $B^N(k)$.
At time $T^N_n$, write $\mathbf x=\mathbf X^N_{T^N_n-}$ and
$\mathbf S^N_n=\{\ell_1,\ell_2,\ell_3\}$ with $\ell_1>\ell_2>\ell_3$. The particle of rank $\ell_1$
jumps onto the particle of rank $\ell_2$ if $R^N_n=0$, and onto the particle of rank $\ell_3$ if
$R^N_n=1$:
\[
X^N_{T^N_n}(\sigma_{\mathbf x}(\ell_1))=
\begin{cases}
	x_{\sigma_{\mathbf x}(\ell_2)}, & R^N_n=0,\\[2pt]
	x_{\sigma_{\mathbf x}(\ell_3)}, & R^N_n=1,
\end{cases}
\qquad
X^N_{T^N_n}(j)=x_j\quad\text{for }j\ne\sigma_{\mathbf x}(\ell_1).
\]

Let $\mathcal F_t$ be the sigma algebra generated by the noise up to time $t$.  The following lemma establishes translation
invariance and monotonicity with respect to the initial configuration. For $\mathbf z\in\BB R^N$, let $\mathbb P_{\mathbf z}$ be the law of the
process $\mathbf X^N$ started from $\mathbf z$ and $\mathbb E_{\mathbf z}$ the expectation with respect to  $\mathbb P_{\mathbf z}$. We say $\mathbf x \preceq \mathbf z$ if
$x_{(k)} \le z_{(k)}$ for all $k = 1,\cdots,N$.
\begin{remark}\label{rem:law}
This is a modification of the graphical construction of the $(N,p)$-BBM in
\cite{GSL21}, with $k=3$, rate $\lambda=1/3$ and $p(1,2)=1-\theta$,
$p(1,3)=\theta$, $p(2,3)=0$. The only change concerns which coordinate of the
Brownian motion drives each particle between jumps. In \cite{GSL21} it is the
one given by the particle's label, and here it is the one
given by its rank at the last jump time. It does not
change the law of the process. Indeed, the coordinate used by each particle on
$[T^N_{n-1},T^N_n)$ is fixed at time $T^N_{n-1}$, while the increments of
$\mathbf B^N$ after $T^N_{n-1}$ are independent of the past and their law is
invariant under permutations of the coordinates. Hence between jumps the
particles still perform independent Brownian motions, and $\mathbf X^N$ is the
$(3,\theta)$-BBM.
\end{remark}

\begin{lemma}\label{lem:coupling}
	The process $(\mathbf X^N_t)_{t\ge 0}$ satisfies the following two properties 
	\begin{itemize}
		\item[a)] If $\mathbf z\preceq\widetilde{\mathbf z}$, the processes started from
		$\mathbf z$ and $\widetilde{\mathbf z}$ can be constructed on the same probability space so that
		$\mathbf X^N_t\preceq \widetilde {\mathbf X}^N_t$ for all $t\ge0$. 
		\item[b)] For $a\in\BB R$, the law of $(\mathbf X^N_t)_{t\ge0}$ under
		$\mathbb P_{\mathbf z+a}$ is the law of $(\mathbf X^N_t+a)_{t\ge0}$ under $\mathbb P_{\mathbf z}$.
	\end{itemize}
\end{lemma}

\begin{proof}	
	In the following we drop the superscript $N$. In both parts it suffices to follow the processes on
	$(0,T_1]$ and then the same argument applies on each later interval $(T_{n-1},T_n]$.
	\begin{itemize}
		\item[a)] 
		
		Let $\mathbf z\preceq\widetilde{\mathbf z}$. 
		The particles $\sigma_{\mathbf z}(k)$ and $\sigma_{\widetilde{\mathbf z}}(k)$ both have
		rank $k$ at time $0$, hence the same driving Brownian motion $B(k)$, then
		\[
		X_{t}(\sigma_{\mathbf z}(k))=z_{(k)}+B_t(k)-B_0(k)
		\le \widetilde{ z}_{(k)}+B_t(k)-B_0(k)=\widetilde{X}_{t}(\sigma_{\widetilde{\mathbf z}}(k)),\,\, k=1,\dots,N, \,\, 0<t<T_1.
		\]
		This implies $\mathbf X_t\preceq\widetilde{\mathbf X}_t$ on this time interval. In particular,  $\mathbf x:=\mathbf X_{T_1-} \preceq \widetilde{\mathbf X}_{T_1-} := \widetilde{\mathbf x}$. At time $T_1$, three particles with ranks $(\ell_1,\ell_2,\ell_3)$ are selected and the particle
		$v:=\sigma_{\mathbf x}(\ell_1)$ jumps in the first process and $\widetilde{v}:=\sigma_{\widetilde{\mathbf x}}(\ell_1)$
		in the second, both onto the particle of rank $\ell$ (this $\ell$ denotes rank $\ell_2$ or $\ell_3$)
		\[
		X_{T_1}(v)=x_{(\ell)}\le \widetilde{ x}_{(\ell)}=\widetilde{X}_{T_1}(\widetilde{ v}),
		\]
		and for $k\neq\ell_1$ nothing changes. Hence,
		for every $k$, the particle $\sigma_{\mathbf x}(k)$ lies below the particle
		$\sigma_{\widetilde{\mathbf x}}(k)$ after the jump, and the fact above gives
		$\mathbf X_{T_1}\preceq \widetilde{\mathbf X}_{T_1}$.
		\item[b)] Let $\widetilde{\mathbf z}=\mathbf z+a$. Since
		$\sigma_{\mathbf z+a}=\sigma_{\mathbf z}$, each particle $u$ has the same rank
		$r_0(u)=\sigma^{-1}_{\mathbf z}(u)$ in both configurations, hence the same driving
		Brownian motion. Let $\widetilde{\mathbf X}$ the process started from $\widetilde{\mathbf z}$. Then, 
		for $0<t<T_1$, we have 
		\[
		\widetilde{ X}_t(u)=z_u+a+B_{t}(r_0(u))-B_{0}(r_0(u))=X_t(u)+a,\qquad u\in\mathcal N .
		\]
		In particular, $\widetilde{\mathbf X}_{T_1-}=\mathbf x+a$, where $\mathbf x:=\mathbf X_{T_1-}$.
		At time $T_1$ the same as in part a) happens then for $v:=\sigma_{\mathbf x}(\ell_1)$
		\[
		\widetilde{ X}_{T_1}(v)=(\mathbf x+a)_{\sigma_{\mathbf x}(\ell)}=x_{\sigma_{\mathbf x}(\ell)}+a=X_{T_1}(v)+a,
		\]
		and $\widetilde{X}_{T_1}(u)=x_u+a=X_{T_1}(u)+a$ for $u\neq v$.
	\end{itemize}
	\end{proof}	
	
The following lemma allows us to construct the $(3,\theta)$-BBM on the same probability space as a
family of standard branching Brownian motions whose branching rate is at least the maximal
fertility. For a configuration $\mathbf x$ and a label $v$, let $r_v$ be the number of particles of
$\mathbf x$ above $v$. For labels $v\neq w$ with $x_v<x_w$, the number of particles strictly between
$v$ and $w$ is $r_v-r_w-1$, and the particle $v$ jumps onto $w$ at rate
\[
q_{\mathbf x}(v,w)=\frac{2\big(\theta(r_v-r_w-1)+(1-\theta)r_w\big)}{(N-1)(N-2)};
\]
we set $q_{\mathbf x}(v,w)=0$ if $x_v\ge x_w$. For $j\in\{0,\dots,N-1\}$ and $w$ with $r_w=j$, the
rate at which $w$ receives copies is
\begin{equation}\label{eq: beta_N}
    \beta_N(j):=\sum_v q_{\mathbf x}(v,w)=\frac{(N-1-j)\big(\theta(N-2-j)+2(1-\theta)j\big)}{(N-1)(N-2)}.
\end{equation}
Let $\beta_N:=\max_j\beta_N(j)$ be its maximum over all ranks.
$\beta_N$ is the microscopic counterpart of the maximum in \eqref{eq: beta}.

\begin{lemma}\label{lem:constructions}
For every $N\ge 3$ and $\theta \in (0,1)$ the $(3,\theta)$-BBM $(\mathbf X^N_t)_{t\ge 0}$ with $\mathbf X^N_0 =\boldsymbol \xi^N_0$ can be
coupled with a BBM with branching rate $\beta \ge \beta_N$, started from the deterministic configuration $\boldsymbol \xi^N_0$, which dominates it at all
times. In particular, for every $\mu'>0$ and $t\ge0$,
\begin{equation}\label{eq:mto}
\mathbb{E}\Big(\sum_{u\in \mathcal N}e^{\mu'X^N_t(u)}\Big)\le e^{(\frac{\mu'^2}2+\beta)t}\sum_{i=1}^Ne^{\mu'\xi_i^N}.
\end{equation}
\end{lemma}

\begin{proof}
	We proceed as in \cite{Groisman2020}. Let $\mathbf Y$ be a BBM with branching rate
	$\beta\ge\beta_N$ started from $\boldsymbol\xi^N_0$. Let $(\tau_i)_{i\ge1}$ be the branching times
	(in increasing order), and let $(l_i)_{i\ge1}$ be the corresponding labels of the branching
	particles. The initial particles have labels $1,\dots,N$, and at the $i$-th branching time
	$\tau_i$ the branching particle, with label $l_i$, keeps its label and its child gets label
	$N+i$. Let $\mathcal N_t$ be the set of labels of the particles of $\mathbf Y$ at time $t$. Let
	$(U_i)_{i\ge1}$ and $(V_i)_{i\ge1}$ be independent uniform random variables on $[0,1]$,
	and independent of $\mathbf Y$. We construct $\mathbf L_t=(L^1_t,\dots,L^N_t)\in\mathbb N^N$ and set
	$X^N_t(k):=Y_{L^k_t}(t)$, $k=1,\dots,N$, as follows.
	
	At time $0$ we set $\mathbf L_0=(1,\dots,N)$. Suppose that $\mathbf L$ has been constructed up to time $\tau_i-$. Suppose that
	$l_i=L^w_{\tau_i-}$ for some $w$, and that $U_i\le\beta_N(r_w)/\beta$. Listing the particles below $w$ from the highest
	to the lowest as $v_1,\dots,v_{N-1-r_w}$, we take $v=v_n$ for the smallest $n$ such that
	\[
	V_i\le\frac{1}{\beta_N(r_w)}\sum_{l=1}^{n}q_{\mathbf X^N_{\tau_i-}}(v_l,w),
	\]
	and set $L^{v}_{\tau_i}:=N+i$. Otherwise $\mathbf L$ does not change. It is straightforward to check that $\mathbf X^N$ is the $(3,\theta)$-BBM started from
	$\boldsymbol\xi^N_0$. Since $L^1_t,\dots,L^N_t$ are distinct labels in $\mathcal N_t$,
	\[
	\sum_{k=1}^Ne^{\mu'X^N_t(k)}\le\sum_{u\in\mathcal N_t}e^{\mu'Y_u(t)},
	\]
	and the many-to-one formula for the BBM gives \eqref{eq:mto}.
	
\end{proof}
\subsection{An additive functional for the \texorpdfstring{$(3,\theta)$}{(3,theta)}-BBM}\label{sec:drift}

As mentioned previously in Subsection \ref{sec:strategy} for $\mu>0$ and $c> 0$ we define an additive functional $S_\mu$ of $(\mathbf X_t^N)_{t\ge 0}$ and its version in a moving frame $W_t$ as
\begin{equation}\label{eq:functionals}
	S_\mu(\mathbf X_t^N):=\frac{1}{N}\sum_{u\in\mathcal{N}}e^{\mu X^N_t(u)},\qquad W_t := S_\mu(t)e^{-\mu c t},\qquad t\ge 0.
\end{equation}
respectively. Furthermore, we define $y(t):= \mathbb E(W_t)$. 

\begin{lemma}\label{lem:dynkin}
	Let $N\ge3$, $\mu>0$ and $\delta\in(0,1)$. Assume  $c_\rho(\mu)$ as in \eqref{eq:disp}, and let
	$\delta_N:=\frac{\delta N}{N-2}$ and  $\kappa_{\delta}:=\mu(c-c_{\rho}(\mu))-2\delta_N$. For $0\le r\le t$,
	\begin{equation}\label{eq:dynkin}
		y(t)-y(r)\le\int_r^t\Big(-\kappa_{\delta}\,y(s)+\BB E\,e^{\mu(\mathcal{Q}_\delta(\mathbf X^N_s)-cs)}\Big)\,ds.
	\end{equation}
\end{lemma}
\begin{proof}
	We start by applying the generator $\mathcal{L}$ as in \eqref{eq:gen3theta} to $S_{\mu}$
	Let $\mathbf{x}=\{x_1,\cdots,x_N\}$ have distinct coordinates. We compute the Brownian part and the jump part of $\mathcal LS_\mu(\mathbf{x})$ separately and bound the growth rates by rank. We start with the Brownian part. Since $\partial_j S_{\mu}(x)=\mu/N e^{\mu x_j}$ and $ \partial_j^2S_{\mu}(x)=\mu^2/N e^{\mu x_j}, $ 
	the Brownian part of $\mathcal LS_\mu(\mathbf{ x})$ is 
	\[
	\frac12\sum_{j=1}^N\partial_j^2S_\mu(x)=\frac1N\sum_{j=1}^N\frac{\mu^2}2e^{\mu x_j}
	=\frac{\mu^2}2\,S_\mu(x).
	\]
	For the jump part let $i,j,k$ be pairwise
	distinct. The maps $\varPsi^{\max}_{i,j,k}$ and $\varPsi^{\mathrm{med}}_{i,j,k}$ (as defined in Section~\ref{sec:model}) change only the
	coordinate $m^*=\argmin(x_i,x_j,x_k)$, from $\min\{x_i,x_j,x_k\}$ to $\max\{x_i,x_j,x_k\}$ and to
	$\operatorname{med}\{x_i,x_j,x_k\}$ respectively. Hence
	\[
	S_\mu\big(\varPsi^{\max}_{i,j,k}(\mathbf x)\big)-S_\mu(\mathbf x)
	=\frac1N\Big(e^{\mu\max\{x_i,x_j,x_k\}}-e^{\mu\min\{x_i,x_j,x_k\}}\Big),
	\]
	\[
	S_\mu\big(\varPsi^{\mathrm{med}}_{i,j,k}(\mathbf x)\big)-S_\mu(\mathbf x)
	=\frac1N\Big(e^{\mu\operatorname{med}\{x_i,x_j,x_k\}}-e^{\mu\min\{x_i,x_j,x_k\}}\Big),
	\]
	and the jump part of $\CAL LS_\mu(\mathbf x)$ in \eqref{eq:gen3theta} equals
	\begin{equation}\label{eq:jump-ordered}
		\frac{\lambda}{N(N-1)(N-2)}\sum_{\substack{i,j,k\\ \text{pairwise distinct}}}
		\Big[\theta\,e^{\mu\max\{x_i,x_j,x_k\}}+(1-\theta)\,e^{\mu\operatorname{med}\{x_i,x_j,x_k\}}
		-e^{\mu\min\{x_i,x_j,x_k\}}\Big].
	\end{equation}
	Since the sum in \eqref{eq:jump-ordered} runs over all ordered triples, it is invariant under
	permutations of $(i,j,k)$. Since $\mathbf x$ has pairwise distinct coordinates, exactly one of
	$i,j,k$ realises the maximum of $\{x_i,x_j,x_k\}$, and by symmetry each of the three positions
	contributes equally; hence
	\[
	\sum_{\substack{i,j,k\\ \text{pairwise distinct}}}e^{\mu\max\{x_i,x_j,x_k\}}
	=3\sum_{\substack{i,j,k\\ \text{pairwise distinct}}}e^{\mu x_i}\,\ind \{x_j,x_k<x_i\},
	\]
	and similarly for the median and the minimum. Therefore
	\eqref{eq:jump-ordered} equals
	\[\begin{aligned}
		\frac{3\lambda}{N(N-1)(N-2)}\sum_{\substack{i,j,k\\ \text{pairwise distinct}}}e^{\mu x_i}
		\Big[&\theta\,\ind\{x_j,x_k<x_i\}\\
		&+(1-\theta)\,\ind\{x_i=\operatorname{med}\{x_i,x_j,x_k\}\}-\ind\{x_j,x_k>x_i\}\Big].
	\end{aligned}\]
	For fixed $i$, define
	$r_i=\#\{l\colon x_l>x_i\}$. The number of ordered pairs $(j,k)$ of distinct labels different from $i$ with both
	$x_j,x_k<x_i$ is $(N-1-r_i)(N-2-r_i)$; with $x_i$ the median it is $2r_i(N-1-r_i)$; and with both
	$x_j,x_k>x_i$ it is $r_i(r_i-1)$. Hence the jump part of $\CAL LS_\mu(\mathbf x)$ equals
	\[
	\frac{3\lambda}{N(N-1)(N-2)}\sum_{i=1}^Ne^{\mu x_i}
	\Big[\theta(N-1-r_i)(N-2-r_i)+2(1-\theta)\,r_i(N-1-r_i)-r_i(r_i-1)\Big],
	\]
	With
	\[
	a_r:=\frac{\binom{N-1-r}2}{\binom{N-1}2}=\frac{(N-1-r)(N-2-r)}{(N-1)(N-2)},\qquad
	b_r:=\frac{r(N-1-r)}{\binom{N-1}2}=\frac{2r(N-1-r)}{(N-1)(N-2)}.
	\]
	\[
	d_r:=\frac{\binom r2}{\binom{N-1}2}=\frac{r(r-1)}{(N-1)(N-2)},
	\]
	Since $\lambda=\frac13$ and $a_r=1-b_r-d_r$, writing  $h(r):=\frac{(\rho-1)\,b_r-(\rho+2)\,d_r}{1+\rho}$ the jump part of $\CAL LS_\mu(\mathbf x)$ equals
	\begin{equation}\label{eq: jumppart}
		\frac1N\sum_{i=1}^N\big(\theta a_{r_i}+(1-\theta)b_{r_i}-d_{r_i}\big)e^{\mu x_i}
		=\frac{1}{1+\rho}\,S_\mu(\mathbf x)+\frac1N\sum_{i=1}^Nh(r_i)\,e^{\mu x_i}.
	\end{equation}
We want to find a bound for  $R_\mu(\mathbf x)=\frac1N\sum_{i=1}^Nh(r_i)\,e^{\mu x_i}$. 
Since
	$d_r\ge0$,
	\begin{equation}\label{eq:hbound}
		h(r)\le\frac{(\rho-1)^+}{1+\rho}\,b_r\le b_r\qquad\text{for every }r\in\{0,\dots,N-1\}.
	\end{equation}
	In particular, if $\rho\le1$ then $h\le0$ and $R_\mu\le0$. Moreover
	$b_r\le\min\big(1,\frac{2r}{N-2}\big)$, because $a_r+b_r+d_r=1$ and
	\[
	b_r=\frac{2r(N-1-r)}{(N-1)(N-2)}\le\frac{2r(N-1)}{(N-1)(N-2)}=\frac{2r}{N-2}.
	\]
 Set $\delta_N:=\frac{\delta N}{N-2}$. We split the particles into two
	groups.
	\begin{itemize}
		\item If $r_i<\lceil\delta N\rceil$, then $r_i\le\lceil\delta N\rceil-1<\delta N$, so
		by \eqref{eq:hbound} $h(r_i)\le b_{r_i}\le\frac{2r_i}{N-2}<2\delta_N$.
		\item If $r_i\ge\lceil\delta N\rceil$, then particle $i$ is not among the
		$\lceil\delta N\rceil$ highest particles, so $x_i\le \mathcal Q_{\delta}(\mathbf x)$; and by
		\eqref{eq:hbound} and $b_{r_i}\le1$, $h(r_i)\le1$.
	\end{itemize}
	With these bounds,
	\[
	R_\mu(\mathbf x)
	\le2\delta_N\cdot\frac1N\sum_{i\colon r_i<\lceil\delta N\rceil}e^{\mu x_i}
	+\frac1N\sum_{i\colon r_i\ge\lceil\delta N\rceil}e^{\mu x_i}.
	\]
	The first sum is at most $NS_\mu(\mathbf x)$. The second has at most $N$ terms, each at
	most $e^{\mu \mathcal Q_{\delta}(\mathbf x)}$. Hence
	\[
	R_\mu(\mathbf x)\le2\delta_N\,S_\mu(\mathbf x)+e^{\mu \mathcal Q_{\delta}(\mathbf x)},
	\]
	and since $\mathcal LS_\mu=\mu\,c_{\rho}(\mu)\,S_\mu+R_\mu$, we obtain
	\[
	\mathcal LS_\mu(\mathbf x)\le\big(\mu\,c_{\rho}(\mu)+2\delta_N\big)\,S_\mu(\mathbf x)
	+e^{\mu \mathcal Q_{\delta}(\mathbf x)} .
	\]
Furthermore
	\begin{align}\label{eq:driftW}
		(\partial_t+\CAL L)W\le \big(\mu c_{\rho}(\mu)+2\delta_N-\mu c\big)W+e^{\mu \mathcal Q_\delta (X^N_t)-\mu ct}.
	\end{align}
	  Let $\tau_n=\inf\{t:\ \max_{u\in\mathcal N}X^{N}_t(u)\ge n\}$. Stopping at $\tau_n$, 
	  by It\^o's formula,
	  $W_{t\wedge\tau_n}-W_0-\int_0^{t\wedge\tau_n}(\partial_s+\CAL L)W_s\,ds$ is a
	  martingale. Fix $0\le r\le t$ and let $A_n:=\{\tau_n>r\}$. Since $A_n\in\CAL F_r$ and
	  $r\wedge\tau_n=r$ on $A_n$, Dynkin's formula for the stopped process and
	  \eqref{eq:driftW} give
	  \begin{equation}\label{eq:stoppedW}
	  	\BB E\big[W_{t\wedge\tau_n}\ind_{A_n}\big]
	  	\le\BB E\big[W_r\ind_{A_n}\big]
	  	+\BB E\Big[\ind_{A_n}\int_r^{t\wedge\tau_n}\big(-\kappa_{\delta}\,W_s+e^{\mu(\mathcal Q_\delta(\mathbf X^N_s)-cs)}\big)\,ds\Big] .
	  \end{equation}
	   The maximum is continuous and bounded on $[0,t]$, and almost surely $\tau_n>t$ for all $n$ large
	  enough, so $W_{t\wedge\tau_n}\ind_{A_n}\to W_t$, and
	  Fatou's lemma gives $y(t)\le\liminf_n\BB E[W_{t\wedge\tau_n}\ind_{A_n}]$. On the
	  right, $\BB E[W_r\ind_{A_n}]\le y(r)$. By \eqref{eq:mto},
	  $y(s)\le e^{(\mu^2/2+\beta)s}S_\mu(\mathbf X_0^N)$, and also \footnote{$S_\mu(\mathbf x)
	  	\ge\frac1N\sum_{j=1}^{k}e^{\mu x_{(j)}}
	  	\ge\frac kN\,e^{\mu x_{(k)}}
	  	\ge\delta\,e^{\mu\mathcal Q_\delta(\mathbf x)},
	  	k:=\lceil\delta N\rceil .$}
	  \[
	  \BB E\Big[e^{\mu(\mathcal Q_\delta(\mathbf X^N_s)-cs)}\Big]
	  \le\delta^{-1}\,\BB E\,S_\mu(\mathbf X^N_s)
	  \le\delta^{-1}e^{(\mu^2/2+\beta)s}\,S_\mu(\mathbf X^N_0).
	  \]
	  The integral is dominated by $\int_0^t(|\kappa_\delta|\,W_s+e^{\mu(\mathcal Q_\delta(\mathbf X^N_s)-cs)})\,ds$, which is
	  integrable by the bounds above; dominated convergence and Fubini's theorem then give
	  \[
	  y(t)\le y(r)+\int_r^t\big(-
	  \kappa_\delta\,y(s)+\BB E\,e^{\mu(\mathcal Q_\delta(\mathbf X^N_s)-cs)}\big)\,ds .
	  \]

\end{proof}

The map $t\to S_{\mu}(\mathbf X_t^N)$ is not continuous at the jump times of $\mathbf X^N$. Nonetheless, we can prove that the map $t\to y(t)$ is actually continuous.

\begin{lemma}\label{lem:y-continuous}
	The map $t\mapsto y(t)$ is continuous on $[0,\infty)$.
\end{lemma}
\begin{proof}
	Let $g(t):=\BB E\,S_\mu(\mathbf X^N_t)$ and $b:=\mu^2/2+\beta$ with $\beta\ge\beta_N$, and let
	$0\le r\le t$. By the Markov property at time $r$ and Lemma~\ref{lem:constructions},
	\[
	\BB E\big(S_\mu(\mathbf X^N_t)\mid\CAL F_r\big)\le e^{b(t-r)}S_\mu(\mathbf X^N_r).
	\]
	Also, since jumps only move particles upwards, $X^N_t(u)$ is bounded from below by the trajectory
	that starts at $X^N_r(u)$ and moves with the same Brownian increments as particle $u$ on $[r,t]$.
	Hence
	\[
	\BB E\big(S_\mu(\mathbf X^N_t)\mid\CAL F_r\big)\ge e^{\mu^2(t-r)/2}S_\mu(\mathbf X^N_r).
	\]
	Taking expectations, for $0\le r\le t$,
	\[
	e^{\mu^2(t-r)/2}g(r)\le g(t)\le e^{b(t-r)}g(r),
	\]
	and $0<g(s)<\infty$ for every $s\ge0$ by Lemma~\ref{lem:constructions}. Therefore we can take the limit to obtain $\lim_{r\to t} g(r) = g(t)$. We can use the same procedure taking instead $0\le t\le r$ to obtain the right continuity. Hence $g$ is continuous, and so is
	$y(t).$
\end{proof}

\subsection{The bulk at a fixed time}\label{sec:bulk}

Consider now the configuration $\zeta^{N,\mu}$ with points
\begin{equation}\label{eq:zeta}
	\zeta^{N,\mu}_{j}:=\frac1\mu\log\frac Nj,\qquad j=1,\dots,N.
\end{equation}
 The tail function of $\zeta^{N,\mu}$ is within $1/N$ of $\min(1,e^{-\mu y})$\footnote{For $y<0$, all
	points of $\zeta^{N,\mu}$ are $\ge0>y$, so both terms equal $1$. For $y\ge0$,
	$\zeta^{N,\mu}_{(j)}>y$ if and only if $j<a:=Ne^{-\mu y}\in(0,N]$, so
	$\#\{j\colon\zeta^{N,\mu}_{(j)}>y\}=\lceil a\rceil-1\in[a-1,a)$. Dividing by $N$ gives
	$e^{-\mu y}-\frac1N\le U^{\zeta^{N,\mu}}(y)<e^{-\mu y}$, hence
	$\sup_{y\in\BB R}\big|U^{\zeta^{N,\mu}}(y)-\min(1,e^{-\mu y})\big|\le\frac1N$.}.
The following lemmas establish the convergence at fixed times of the exponential moments of the $\delta$ quantiles of $\mathbf X^N$ to the $\delta$ level of the solution of equation \eqref{eq: hydro} started from an initial condition $\min(1,e^{-\mu y})$. In particular, Lemma \ref{lem:tails} controls the tail of the $\delta$-quantile of $\mathbf X^N$.
\begin{lemma}\label{lem:tails}
	Let $\mu>0$, $s>0$ and $\delta\in(0,1)$. Let $\mathbf X^N$ be the $(3,\theta)$-BBM started
	from $\zeta^{N,\mu}$, and let $\ell_N:=\mu^{-1}\log N$ and
	$C_s:=e^{(\beta+\mu^2/2)s}$ with $\beta \ge 1\ge \beta_N$.
	\begin{enumerate}
		\item[a)] For all $N\ge3$ and all $z\in\BB R$,
		\begin{equation}\label{eq:far}
			\BB P\big(\mathcal Q_\delta(\mathbf X^N_s)>z\big)\le\frac{C_s}\delta\,e^{-\mu z}\,
			\BB P\big(B_s>z-\ell_N-\mu s\big),
		\end{equation}
        where $B_s$ is an standard Brownian motion.
		\item[b)] There are $\vartheta>0$ and $z_1\in\BB R$, independent of $N$, such that for all $N\ge3$
		and all $z\ge z_1$,
		\begin{equation}\label{eq:chernoff}
			\BB P\big(\mathcal Q_\delta(\mathbf X^N_s)>z\big)\le e^{-\vartheta\delta N/2}.
		\end{equation}
	\end{enumerate}
\end{lemma}

\begin{proof}
	 In the proof we drop the superscripts $N$ and $\mu$ from $\zeta$. Let $\ell_N:=\zeta_1=\mu^{-1}\log N$ be the
	highest point of $\zeta$. By Lemma~\ref{lem:constructions}, the
	$(3,\theta)$-BBM started from $\zeta$ can be coupled with a branching
	Brownian motion $(X_t)_{s\ge 0}$, started from the $N$ points $\zeta_1,\dots,\zeta_N$,
	with binary branching at rate $\beta$, which dominates it.  For $z\in\BB R$ and $s\ge 0$ let
	\[
	A(z,s):=\#\{v\in \mathcal{N}_s \colon X_s(v)>z\}.
	\]
	By the domination, $\#\{v\in \mathcal{N}\colon X^{N}_s(v)>z\}\le A(z,s)$. By \eqref{eq:quantile}, $\mathcal Q_{\delta}(X^N_s)>z$
	implies $\#\{v\in \mathcal{N}\colon X^{N}_s(v)>z\}\ge\lceil\delta N\rceil\ge\delta N$, hence
	\begin{equation}\label{eq:AdN}
		\BB P(\mathcal Q_{\delta}(X^N_s)>z)\le\BB P\big(A(z,s)\ge\delta N\big)\qquad\text{for every }z\in\BB R .
	\end{equation}
	
	For $j=1,\dots,N$, let $\mathcal N^j_s\subset \mathcal N_s$ be the set of
	descendants at time $s$ of the initial particle at $\zeta_j$, and let
	\[
	K_j(s):=\#\mathcal N^j_s,\qquad A_j(z,s):=\#\{v\in \mathcal N^j_s\colon X_s(v)>z\},\qquad
	E_j(z,s):=\{A_j(z,s)\ge1\}.
	\]
	Then we can write $A(z,s)=\sum_{j=1}^NA_j(z,s)$; and  by the branching property, the families evolve independently, so
	$A_1(z,s),\dots,A_N(z,s)$ are independent, and so are the pairs $(K_j(s),\ind_{E_j(z,s)})$. In particular, $K_j(s)$ is the population at time $s$ of a Yule process with rate $\beta$ started
	from one individual. 
    \begin{itemize}
        \item[a)] 
    By the many-to-one formula for a BBM with binary
	branching at rate $\beta$,
	\[
	m_j(z,s):=\BB E(A_j(z,s))=e^{\beta s}\,\BB P(\zeta_j^N+B_s>z),
	\]
	where $B_s$ is an standard Brownian motion. By the Markov inequality $\BB P(E_j(z,s))\le m_j(z,s).$ Let $\bar m(z,s):=\frac1N\sum_{j=1}^Nm_j(z,s)$. By linearity, and using a single $B_s$,
	\[
	\bar m(z,s)=e^{\beta s}\,\BB E\Big(\frac1N\#\{j\le N\colon\zeta_j+B_s>z\}\Big).
	\]
	 Take $b= B_s$. Since $\zeta_j=\mu^{-1}\log(N/j)$, we have
$\zeta_j+b>z$ if and only if $j<Ne^{\mu(b-z)}$, so at most $Ne^{\mu(b-z)}$ of the points $\zeta_j+b$ lie above $z$. If
$Ne^{\mu(b-z)}\le1$, that is, if $b\le z-\ell_N$, there are none. Hence
$\frac1N\#\{j\le N\colon\zeta_j+b>z\}\le e^{\mu(b-z)}\,\ind\{b>z-\ell_N\}$, and
        \[
	\bar m(z,s)\le e^{\beta s}e^{-\mu z}\,\BB E\big(e^{\mu B_s}\ind\{B_s>z-\ell_N\}\big).
	\]
        
        We know that\footnote{By exponential tilting (the Cameron--Martin formula at a fixed time),
		$\BB E\big[e^{\mu B_s}F(B_s)\big]=e^{\mu^2s/2}\,\BB E\big[F(B_s+\mu s)\big]$ for every
		measurable $F\ge0$, since $e^{\mu b}e^{-b^2/(2s)}=e^{\mu^2s/2}e^{-(b-\mu s)^2/(2s)}$;
		take $F=\mathbf 1_{(z-\ell_N,\infty)}$.}
	$\BB E\big[e^{\mu B_s}\ind\{B_s>z-\ell_N\}\big]=e^{\mu^2s/2}\,\BB P(B_s>z-\ell_N-\mu s) $. Then, with
	$C_s:=e^{(\beta+\mu^2/2)s}$ we obtain 
	\begin{equation}\label{eq:mbar}
		\bar m(z,s)\le C_s e^{-\mu z}\,\BB P(B_s>z-\ell_N-\mu s),\, \text{for every}\, z\in\BB R.
	\end{equation}
	By Markov's inequality,
	$\BB P(A(z,s)\ge\delta N)\le\frac{\BB E\,A(z,s)}{\delta N}=\frac{\bar m(s,z)}\delta$. With
	\eqref{eq:AdN} and \eqref{eq:mbar},
	\begin{equation*}
		\BB P(\mathcal Q_{\delta}(X^N_s)>z)\le\frac{C_s}\delta\,e^{-\mu z}\,\BB P\big(B_s>z-\ell_N-\mu s\big)
		\qquad\text{for every }z\in\BB R .
	\end{equation*}

\item[b)]  By known facts about the geometric distribution of each $K_j(s)$, we can fix $\vartheta>0$, depending only on
	$\beta$ and $s$ (any $\vartheta<\frac12\log\frac1{1-e^{-\beta s}}$), such that
	$\Lambda(s,\vartheta):=\BB E\big[e^{2\vartheta K_j(s)}\big]<\infty$. Using $A_j(z,s)\le K_j(s)\ind_{\{E_j(z,s)\}}$, we get 
	$e^{\vartheta A_j(z,s)}\le1+\big(e^{\vartheta K_j(s)}-1\big)\ind_{E_j(z,s)}
	\le1+e^{\vartheta K_j(s)}\ind_{E_j(z,s)}$, so by the Cauchy--Schwarz inequality,
	\begin{equation}\label{eq: expAj}
			\BB E\big[e^{\vartheta A_j(z,s)}\big]\le1+\Lambda(s,\vartheta)^{1/2}\,\BB P(E_j(z,s))^{1/2}
		\le1+\Lambda(s,\vartheta)^{1/2}m_j(z,s)^{1/2}.
	\end{equation}
	By the exponential Markov inequality, 
	\[
	\BB P\big(A(z,s)\ge\delta N\big)\le 
	e^{-\vartheta\delta N}\prod_{j=1}^N
	\BB E\big[e^{\vartheta A_j(z,s)}\big]\le \exp\Big(-\vartheta\delta N+\Lambda(s,\vartheta)^{1/2}\sum_{j=1}^Nm_j(z,s)^{1/2}\Big).
	\]
	where in the last inequality we used \eqref{eq: expAj} and $1+x\le e^x$. 
	By the Cauchy--Schwarz inequality,
	$\sum_jm_j(z,s)^{1/2}\le\big(N\sum_jm_j(z,s)\big)^{1/2}=N\,\bar m(z,s)^{1/2}$, and by
	\eqref{eq:mbar}, $\bar m(z,s)^{1/2}\le C_s^{1/2}e^{-\mu z/2}$. Hence
	\[
	\BB P\big(A(z,s)\ge\delta N\big)\le
	\exp\Big(-N\big(\vartheta\delta-(\Lambda(s,\vartheta) C_s)^{1/2}e^{-\mu z/2}\big)\Big).
	\]
	Let $z_1:=\frac2\mu\log\frac{2(\Lambda(s,\vartheta) C_s)^{1/2}}{\vartheta\delta}$, so that
	$(\Lambda(s,\vartheta) C_s)^{1/2}e^{-\mu z/2}\le\frac{\vartheta\delta}2$ for $z\ge z_1$. Note that
	$z_1$ does not depend on $N$. With \eqref{eq:AdN},
	\begin{equation*}
		\BB P(\mathcal Q_{\delta}(X^N_s)>z)\le e^{-\vartheta\delta N/2}\qquad\text{for all }z\ge z_1\text{ and all }N .
	\end{equation*}
\end{itemize}	
\end{proof}

\begin{proposition}\label{lem:expmoment}
	Let $\mu>0$, $s>0$ and $\delta\in(0,1)$. Let $\mathbf X^N$ be the $(3,\theta)$-BBM started
	from $\zeta^{N,\mu}$ (as defined by \eqref{eq:zeta}), and let $U$ be the solution of \eqref{eq: hydro} started from
	$U_0(y)=\min(1,e^{-\mu y})$. Then
	\begin{enumerate}[(a)]
		\item for every $\varepsilon>0$,
		$\BB P\big(\mathcal Q_\delta(X^N_s)>\mathcal Q_\delta(U(s,\cdot))+\varepsilon\big)\to0$
		as $N\to\infty$;
		\item $\limsup_{N\to\infty}\BB E\big[e^{\mu\mathcal Q_\delta(X^N_s)}\big]
		\le e^{\mu\mathcal Q_\delta(U(s,\cdot))}$.
	\end{enumerate}
\end{proposition}

\begin{proof}
		For $y\in \mathbb R$ we write
		\[U_N(s,y):= U^{\mathbf X^N_s}(y)\] for the tail function of $\mathbf X^N_s$ started from $\zeta^{N,\mu}$ and
	$\ell_N:=\mu^{-1}\log N=\zeta^{N,\mu}_{1}$. 
	\begin{itemize}
\item[a)] Since $\sup_{y\in\BB R}\big|U^{\zeta^{N,\mu}}(y)-U_0(y)\big|\to0$,
Theorem~\ref{thm:hdl} gives
\begin{equation}\label{eq:conver}
	\sup_y|U_N(s,y)-U(s,y)|\to0 \quad\text{in probability.}
\end{equation}
Let $\varepsilon>0$ and $y_+:=\mathcal Q_\delta(U(s,\cdot))+\varepsilon$. By
definition of $\mathcal Q_\delta$ and since $U(s,\cdot)$ is non-increasing,
$U(s,y_+)<\delta$. Set $\eta:=\delta-U(s,y_+)>0$ and
\[
A_N:=\Big\{\sup_y|U_N(s,y)-U(s,y)|<\eta/2\Big\},
\]
so that $\BB P(A_N)\to1$ by \eqref{eq:conver}. On $A_N$,
\[
U_N(s,y_+)<U(s,y_+)+\eta/2=\delta-\eta/2<\delta\le\frac{\lceil\delta N\rceil}N,
\]
hence $\mathcal Q_\delta(\mathbf X^N_s)\le y_+$ by \eqref{eq:quantile}. Therefore
\[
\BB P\big(\mathcal Q_\delta(\mathbf X^N_s)>\mathcal Q_\delta(U(s,\cdot))+\varepsilon\big)
=\BB P\big(\mathcal Q_\delta(\mathbf X^N_s)>y_+\big)\le\BB P(A_N^c)\to0 .
\]
		
	\item[b)] 
Let $\varepsilon>0$ and $R>0$, and set
\[
y_+:=\mathcal Q_\delta\big(U(s,\cdot)\big)+\varepsilon,\qquad z_*:=\max(y_+,z_1),\qquad
L_N:=\ell_N+R,
\]
for $z_1$ defined in Lemma \ref{lem:tails}. Since $\ell_N\to\infty$, we have $L_N\ge z_*$ for all $N$ large enough. Splitting
$\BB E[e^{\mu \mathcal Q_\delta(X^{N}_s)}]$ over the events $\{\mathcal Q_\delta(X^{N}_s)\le y_+\}$, $\{y_+<\mathcal Q_\delta(X^{N}_s)\le z_*\}$,
$\{z_*<\mathcal Q_\delta(X^{N}_s)\le L_N\}$ and $\{\mathcal Q_\delta(X^{N}_s)>L_N\}$, and bounding $e^{\mu \mathcal Q_\delta(X^{N}_s)}$ on each of the first three
events by its value at the right endpoint,
\begin{equation}\label{eq: expMb}
	\begin{aligned}
		\BB E\big[e^{\mu \mathcal Q_\delta(X^{N}_s)}\big]\le e^{\mu y_+}
		+e^{\mu z_*}\,\BB P(\mathcal Q_\delta(X^{N}_s)>y_+)
		&+e^{\mu L_N}\,\BB P(\mathcal Q_\delta(X^{N}_s)>z_*)\\
		&+\BB E\big[e^{\mu \mathcal Q_\delta(X^{N}_s)};\mathcal Q_\delta(X^{N}_s)>L_N\big].	
	\end{aligned}
\end{equation}
The second term in the right-hand side of \eqref{eq: expMb} goes to zero as $N\to\infty$ by (a), since $z_*$ does not depend on $N$. Since $e^{\mu\ell_N}=N$, we have $e^{\mu L_N}=Ne^{\mu R}$, and since $z_*\ge z_1$,
Lemma \ref{lem:tails} b) gives that the third term is bounded by $Ne^{\mu R}e^{-\vartheta\delta N/2}\to0$ as $N\to\infty$.

For the fourth term in \eqref{eq: expMb} we use the following
identity\footnote{ For $Y$ a random variable and $L\in \BB R$,
	$e^{\mu Y}=e^{\mu L}+\int_L^Y\mu e^{\mu z}\,dz$ on $\{Y>L\}$ and use Tonelli's theorem}. 
\begin{equation}\label{eq:layercake}
	\BB E\big[e^{\mu \mathcal Q_\delta(X^{N}_s)};\mathcal Q_\delta(X^{N}_s)>L_N\big]=e^{\mu L_N}\,\BB P(\mathcal Q_\delta(X^{N}_s)>L_N)
	+\int_{L_N}^\infty\mu e^{\mu z}\,\BB P(\mathcal Q_\delta(X^{N}_s)>z)\,dz .
\end{equation}
 By \eqref{eq:layercake} and Lemma \ref{lem:tails}, the factor $e^{\mu z}$ cancels the
	factor $e^{-\mu z}$ in \eqref{eq:far}, and the substitution $r=z-\ell_N$ gives
	\[
		\BB E\big[e^{\mu \mathcal Q_\delta(X^{N}_s)};\mathcal Q_\delta(X^{N}_s)>L_N\big]\le\frac{C_s}\delta\Big(\BB P(B_s>R-\mu s)
	+\mu\int_R^\infty\BB P(B_s>r-\mu s)\,dr\Big)=:\frac{C_s}\delta\,\psi(R),
	\]
	which does not depend on $N$. Since
	$\int_0^\infty\BB P(B_s>r-\mu s)\,dr\le\BB E\big[(B_s+\mu s)^+\big]<\infty$ then $\psi(R)\to0$ as $R\to\infty$.

Therefore, for every $\varepsilon>0$ and $R>0$,
\[
\limsup_{N\to\infty}\BB E\big[e^{\mu \mathcal{Q}_\delta( \mathbf X^N_s)}\big]
\le e^{\mu(\mathcal Q_\delta(U(s,\cdot))+\varepsilon)}+\frac{C_s}\delta\,\psi(R).
\]
Letting $R\to\infty$ and then $\varepsilon\rightarrow0$ gives b).
\end{itemize}
\end{proof}

\section{Proof of Proposition \ref{lem:upper}}\label{sec:proof}

The main ingredient of our proof is a Halanay-type inequality~\cite{Hal66}. Halanay's inequality is
the delayed analogue of Gr\"onwall's inequality.It states that if $f$ is nonnegative and continuous on
$[t_0-\mathfrak s',\infty)$ and $f'(t)\le-b f(t)+a\sup_{t-\mathfrak s'\le\sigma\le t}f(\sigma)$ for
$t\ge t_0$, with $b>a>0$, then $f(t)\le k\,e^{-\gamma(t-t_0)}$ for some $k,\gamma>0$. Since
$y(t-\mathfrak s')\le\sup_{t-\mathfrak s'\le\sigma\le t}y(\sigma)$, the inequality
\eqref{eq: delay} is of this type. The following lemma states a version of this result in integrated form. We include a short proof  following~\cite[Lemma~D]{Dri77}.

\begin{lemma}\label{lem:delay}
	Let $0<a<b$ and $\mathfrak s'>0$, and let $y:[0,\infty)\to(0,\infty)$ be continuous with
	\begin{equation}\label{eq: delay}
			y(t)-y(r)\le\int_r^t\big(-b\,y(s)+a\,y(s-\mathfrak s')\big)\,ds
		\qquad\text{for all }\mathfrak s'\le r\le t .
	\end{equation}
	Let $\gamma\ge0$ satisfy $\gamma+a\,e^{\gamma\mathfrak s'}\le b$, and set
	$M:=\max_{0\le s\le\mathfrak s'}y(s)$. Then
	\[
	y(t)\le M\,e^{-\gamma(t-\mathfrak s')}\qquad\text{for all }t\ge\mathfrak s' .
	\]
	In particular, taking $\gamma=0$, $y(t)\le M$ for all $t\ge0$.
\end{lemma}

\begin{proof}
	We follow the proof of Halanay's inequality in \cite[Lemma~D, p.~390]{Dri77}, adapted to the
	integrated form. Fix $k>1$ and set \[w(t):=kM\,e^{-\gamma(t-\mathfrak s')}\]
	 for $t\ge0$. Since
	$w(t)\ge kM>M$ for $t\in[0,\mathfrak s']$, we have $y(t)<w(t)$ on $[0,\mathfrak s']$. Suppose that $y(t)\ge w(t)$
	for some $t>\mathfrak s'$, and let $t_1:=\inf\{t\ge\mathfrak s':y(t)\ge w(t)\}$. By continuity,
	$t_1>\mathfrak s'$, $y(t_1)=w(t_1)$ and $y(t)<w(t)$ for $t\in\textit{}[0,t_1)$.
	
	For $s\ge\mathfrak s'$ let $F(s):=-b\,y(s)+a\,y(s-\mathfrak s')+\gamma\,w(s)$. Since $t_1-\mathfrak s'<t_1$, we have
	$y(t_1-\mathfrak s')<w(t_1-\mathfrak s')=e^{\gamma\mathfrak s'}w(t_1)$, hence
	\[
	F(t_1)<\big(-b+a\,e^{\gamma\mathfrak s'}+\gamma\big)\,w(t_1)\le0 .
	\]
	By continuity there is $z\in(\mathfrak s',t_1)$ such that $F(t)<0$ for $t\in [z,t_1]$. Since
	$w(t_1)-w(z)=-\gamma\int_z^{t_1}w(s)\,ds$, the hypothesis gives
	\[
	(y-w)(t_1)-(y-w)(z)\le\int_z^{t_1}F(s)\,ds<0 .
	\]
	As $y(t_1)-w(t_1)=0$, this means $y(z)>w(z)$, which contradicts $y(t)<w(t)$ for $t\in [0,t_1)$. Therefore
	$y(t)<kM\,e^{-\gamma(t-\mathfrak s')}$ for all $t\ge\mathfrak s'$, and letting $k\rightarrow1$ gives
	the claim. 
\end{proof}

\begin{proof}[Proof of Proposition \ref{lem:upper}]
Fix $\varepsilon>0$ and $c:=c^*_{\rho}+\varepsilon$. Take $\mu =\mu_{\rho}^*$ with $\kappa=\mu(c-c_{\rho}(\mu)) = \mu \varepsilon>0$. At any time $t\ge 0$,
$e^{\mu\max_{u\in\mathcal N}X_t^N(u)}\le\sum_ue^{\mu X_t^N(u)}=NS_\mu(\mathbf X_t^N)$. Taking logarithm and setting $M_\mu(\mathbf  X_t^N) := \mu^{-1}\log S_\mu(\mathbf X_t^N)$
 we obtain
\[
\max_{u\in\mathcal N}X_t^N(u)\le M_\mu(\mathbf X_t^N)+\mu^{-1}\log N .
\]
Consider $W_t$ and $y(t)$ as defined in \eqref{eq:functionals}. Using $M_\mu(\mathbf X^N_t) = \mu^{-1}\log W_t+ct$, we
get
\[
\max_{u\in\mathcal N}X^N_t(u)\le ct+ \mu^{-1}\log N+\mu^{-1}\log W_t .
\]
Taking expectations and using Jensen's inequality 
\begin{equation}\label{eq:maxbound}
	\BB E\Big(\max_{u\in\mathcal N}X^N_t(u)\Big)\le ct+\mu^{-1}\log N+\mu^{-1}\log \mathbb{E}W_t.
\end{equation}
 Fix $\delta\in(0,\kappa/4)$ and $N_1$ such that $2\delta_N\le\kappa/2$
for $N\ge N_1$, so that $\kappa_\delta:=\kappa-2\delta_N\ge\kappa/2$. By Lemma~\ref{lem:dynkin}, for
$0\le r\le t$,
\[
y(t)-y(r)\le\int_r^t\Big(-\kappa_\delta\,y(s)+\BB E\,e^{\mu(\mathcal Q_\delta(\mathbf X^N_s)-cs)}\Big)\,ds.
\]
Let $\mathfrak s'>0$, to be chosen below, and $s\ge\mathfrak s'$. By the Markov
property at time $s-\mathfrak s'$,
\[
\BB E\big[e^{\mu(\mathcal Q_\delta(\mathbf X^N_s)-cs)}\big]
=e^{-\mu cs}\,\BB E\Big[\BB E_{\mathbf X^N_{s-\mathfrak s'}}\big[e^{\mu\mathcal Q_\delta(\mathbf X^N_{\mathfrak s'})}\big]\Big].
\]
Using the profile from \eqref{eq:zeta} we have $\mathbf X^N_{s-\mathfrak s'} \preceq M_\mu(\mathbf X^N_{s-\mathfrak s'})+\zeta^{N,\mu}$\footnote{For $\mathbf x\in\mathbb R^N$, the $j\in[0,N]$ highest points of $\mathbf x$ lie at or above $x_{(j)}$, so
	$j\,e^{\mu x_{(j)}}\le NS_\mu(\mathbf x)$, that is,
	$x_{(j)}\le M_\mu(\mathbf x)+\frac1\mu\log\frac Nj=M_\mu(\mathbf x)+\zeta^{N,\mu}_{(j)}$.
	Since $j\mapsto\zeta^{N,\mu}_{(j)}$ is decreasing, the right-hand side is the $j$-th
	largest point of $M_\mu(\mathbf x)+\zeta^{N,\mu}$.
	}, 
so by Lemma \ref{lem:coupling} we have
\begin{align*}
\BB E_{\mathbf X^N_{s-\mathfrak s'}}\big[e^{\mu\mathcal Q_\delta(\mathbf X^N_{\mathfrak s'})}\big]
&\le\BB E_{M_\mu(\mathbf X^N_{s-\mathfrak s'})+\zeta^{N,\mu}}\big[e^{\mu\mathcal Q_\delta(\mathbf X^N_{\mathfrak s'})}\big]\\
&=e^{\mu M_\mu(\mathbf X^N_{s-\mathfrak s'})}\,\BB E_{\zeta^{N,\mu}}\big[e^{\mu\mathcal Q_\delta(\mathbf X^N_{\mathfrak s'})}\big]
=S_\mu(\mathbf X^N_{s-\mathfrak s'})\,\BB E_{\zeta^{N,\mu}}\big[e^{\mu\mathcal Q_\delta(\mathbf X^N_{\mathfrak s'})}\big].
\end{align*}
	Since $e^{-\mu cs}S_\mu(\mathbf X^N_{s-\mathfrak s'})=e^{-\mu c\mathfrak s'}W_{s-\mathfrak s'}$, we obtain
\[
\BB E\big[e^{\mu(\mathcal Q_\delta(\mathbf X^N_s)-cs)}\big]\le m_N(\mathfrak s')\,y(s-\mathfrak s'),
\qquad m_N(\mathfrak s'):=e^{-\mu c\mathfrak s'}\,
\BB E_{\zeta^{N,\mu}}\big[e^{\mu\mathcal Q_\delta(\mathbf X^N_{\mathfrak s'})}\big],
\]
and hence, for $\mathfrak s'\le r\le t$,
\[
y(t)-y(r)\le\int_r^t\Big(-\kappa_\delta\,y(s)+m_N(\mathfrak s')\,y(s-\mathfrak s')\Big)\,ds.
\]
Let $U$ be the solution of \eqref{eq:hydro} with
 $U(0,\cdot)=\min(1,e^{-\mu\,\cdot})$. By Lemma~\ref{lem:pde} we can fix $\mathfrak s'$ such that
 \begin{equation}\label{eq:sprime}
 	\mathcal Q_\delta\big(U(\mathfrak s',\cdot)\big)\le\big(c^*_{\rho}+\tfrac\varepsilon2\big)\mathfrak s'
 	\qquad\text{and}\qquad 2e^{-\mu\varepsilon\mathfrak s'/2}\le\frac\kappa4 .
 \end{equation}
Hence
 Proposition~\ref{lem:expmoment} ensures there exists a $N_0\ge N_1$, depending on $\varepsilon,\mu,\delta,\mathfrak s'$ but
 not on $t$, such that for $N\ge N_0$
 \[
 m_N(\mathfrak s')\le2e^{\mu(\mathcal Q_\delta(U(\mathfrak s',\cdot))-c\mathfrak s')}
 \le2e^{-\mu\varepsilon\mathfrak s'/2}\le\frac\kappa4<\kappa_\delta ,
 \]
 where the second inequality uses \eqref{eq:sprime}.
By \eqref{eq:mto}, $y(t)\le e^{(\mu^2/2+\beta)t}S_\mu(\mathbf X^N_0)$, so $y$ is finite on
$[0,\mathfrak s']$, and continuity of $y(t)$ (Lemma~\ref{lem:y-continuous}) and Lemma~\ref{lem:delay} gives $y(t)\le M:=\sup_{[0,\mathfrak s']}y$
for all $t\ge0$. Substituting this in \eqref{eq:maxbound},
\[
\BB E\Big(\max_{u\in\mathcal N}X^N_t(u)\Big)\le ct+\mu^{-1}\log N+\mu^{-1}\log M
\qquad\text{for all }t\ge0 .
\]
Since $N$ is fixed and $M$ does not depend on $t$, dividing by $t$ and letting
$t\to\infty$, \eqref{eq:speed} gives $w_N\le c^*_{\rho}+\varepsilon$ for every
$N\ge N_0$. Hence $\limsup_Nw_N\le c^*_{\rho}+\varepsilon$, and since $\varepsilon>0$ is
arbitrary, $\limsup_N w_N\le c^*_{\rho}$.

\end{proof}

\begin{remark}\label{rem:general}
	We expect that this method can be adapted without new input to generalize this result to a wide
	class of $(N,p)$-BBM for which the hydrodynamic limit is of the monostable kind. Let $k\ge2$ and
	let $p$ satisfy $\hat p(1)>0$ and $\hat p(k-1)>0$. Then $G_p(u):=h_p(1-u)$ satisfies
	\eqref{eq:Fcond}, with $G_p'(0)=\lambda k\,\hat p(k-1)$ and $G_p'(1)=-\lambda k\,\hat p(1)$. Let
	$c^*_p$ be the minimal speed of the travelling fronts of $\partial_tu=\frac12\partial_{xx}u+G_p(u)$.
	We expect the proof of Proposition~\ref{lem:upper} to extend to the $(N,p)$-BBM and give
	$\limsup_{N\to\infty}w_N\le c^*_p$, which, together with the lower bound of \cite{GSL21}, would
	give $\lim_{N\to\infty}w_N=c^*_p$. In general, $c^*_p$ is not explicit. For $k=3$, however,
	\[
	G_p(u)=3\lambda u(1-u)(a+bu),\qquad a=p(1,3)+p(2,3),\quad b=p(1,2)-p(2,3).
	\]
	The front is pulled with $c^*_p=\sqrt{6\lambda a}$ if $b\le 2a$, and pushed with
	$c^*_p=\sqrt{3\lambda}\,(2a+b)/(2\sqrt b)$ if $b>2a$ \cite{HadelerRothe1975}.
\end{remark}

\begin{remark}
 For fixed $k$, the
reaction term $G_p(u):=h_p(1-u)$ of every $(N,p)$-BBM satisfies $G_p(0)=G_p(1)=0$ and $G_p>0$ on
$(0,1)$. Hence
\eqref{eq:Fcond} can only fail when $G_p'(0)=0$ or $G_p'(1)=0$, which are the degenerate cases. Those are not covered in Remark~\ref{rem:general} and we list them below.
 First, the target may never be among the $n<k$ highest particles of the tuple, that is,
		$p(i,j)=0$ whenever $j>k-n$. Then the $n$ highest particles of the system never receive a jump. In this case
		$G_p(U)=O(U^{n+1})$ as $U\to0$, so $G_p'(0)=0$. 
		Second, the jumping particle may never be among the $n$ lowest particles of the tuple, that is,
		$p(i,j)=0$ whenever $i\le n$. Then the $n$ lowest particles of the system never jump. In this
		case $G_p(U)=O\big((1-U)^{n+1}\big)$ as $U\to1$, so $G_p'(1)=0$.
		
		We could extend the $(N,p)$ family to allow downward jumps. No hydrodynamic limit is available for
		such dynamics, but one expects the corresponding reaction term to be bistable for some choices of
		$p$. This corresponds to a strong Allee effect, that is, at low density the population declines.
		In contrast with the monostable case, a bistable equation has a unique travelling front
		\cite{FifeMcLeod1977}.
\end{remark}		
	
		\begin{remark}
		If we take $k=N$ and $p(i,j)=0$ for $i\ge2$, we obtain an $(N,p)$-BBM in which only the lowest
		particle of the system jumps. Since $k$ grows with $N$, this case is not covered by
		Theorem~\ref{thm:hdl}. For $\theta\in(0,1)$ we may take
		\[
		p(1,j)=\frac{\theta\,(j-2)+(1-\theta)(N-j)}{\binom{N-1}{2}},\qquad 2\le j\le N,
		\]
		that is, the lowest particle jumps onto the higher of two uniformly chosen particles with
		probability $\theta$, and onto the lower one otherwise. For
		for $\theta=\frac12$ the target is a uniformly chosen particle, so the model is essentially the
		$N$-BBM. Since particles are removed only from the bottom of the population, we expect the
		hydrodynamic limit to be, as for the $N$-BBM, a free boundary problem. It would be interesting to determine whether, and at
		which value of $\theta$, this model undergoes a transition between pulled and pushed fronts and if we have a MSP.
		\end{remark}

\begin{remark}
	A natural continuation is to find the finite-$N$ correction to the speed. Brunet, Derrida and
	coauthors \cite{Brunet1997,Brunet2001,Brunet2006} proposed a phenomenological picture of the
	fluctuations for a family of processes with pulled fronts. In all of these processes, besides the
	front being pulled, the KPP condition holds, that is, the rightmost particle is the most fertile.
	They studied the FKPP equation with a cutoff at level $1/N$, that is, with the reaction term set
	to zero where the proportion of particles above $x$ is below $1/N$, and obtained a correction of
	order $(\log N)^{-2}$. This has been proven for the $N$-branching random walk \cite{Berard2010}
	and for the $L$-BBM \cite{Pain2016}, and for the $(\psi,r,N)$-BBM under suitable conditions \cite{Mercer2026Branching}. For equations of the type \eqref{eq: hydro}, the same cutoff
	analysis was carried out in \cite{Kessler1998,Mendez2005,Benguria2007,Benguria2014}. For
	$\rho\le2$ the correction is still of order $(\log N)^{-2}$, even when the KPP condition fails,
	while for $\rho>2$ it is of order $N^{-(1-2/\rho)}$. Birzu, Hallatschek and Korolev
	\cite{Birzu2018} argued that for pushed fronts a cutoff at level $1/N$ no longer captures the
	correction of the particle system, and that it should instead be placed at level $N^{-\rho/2}$.
	This gives a correction of order $N^{-(\rho/2-1)}$ for $2<\rho<4$, while for $\rho>4$ the
	correction is of order $1/N$ and is determined by the fluctuations in the whole front. To our
	knowledge, no such correction has been proven for a particle system whose hydrodynamic limit does
	not satisfy the KPP condition, which in our setting means $\rho>1$. The proofs for the
	$N$-branching random walk and the $L$-BBM rely on comparisons with branching processes with
	absorption, in which the leading particles are the most fertile. For $\rho>1$ the most fertile
	particles lie in the bulk, and this layer would have to be controlled.
\end{remark}

\section*{Acknowledgments}

We thank Jacob Mercer for insightful discussions.
The first-named author was supported by a fellowship (no.~1146110) from the Secretaría de Ciencia, Humanidades, Tecnología e Innovación (SECIHTI) and by the UNAM Postgraduate Mobility Program (Programa de Movilidad de Posgrado) for a research stay at Inria Paris, during which part of this work was carried out, and thanks the MATHNET team for its hospitality.

During the preparation of this work, the authors used a generative artificial intelligence assistant, interactively, to discuss mathematical arguments, to produce preliminary versions of some proofs, to help prepare the figures and the \LaTeX{} source, and to search for relevant literature. The research questions, the direction of the work, and all decisions regarding its content are the authors' own. All proofs, including those initially drafted with the assistant, were verified in full by the authors and corrected where necessary. The authors take full responsibility for the content of the paper.


\bibliographystyle{amsplain}
{\raggedright
\bibliography{references}}

\end{document}